\documentclass[11pt,reqno]{amsart}
\usepackage[utf8]{inputenc}

\usepackage[dvipsnames]{xcolor}
\usepackage{amsmath,amsfonts,amsthm,amscd,amssymb,mathabx}
\usepackage{mathrsfs}
\usepackage{bm}
\usepackage{cases}

\usepackage{enumitem}
\usepackage{graphicx}
\usepackage{etoolbox}

\usepackage[hypertexnames=false,hyperfootnotes=false]{hyperref}

\numberwithin{equation}{section}

\usepackage[letterpaper, margin=1in]{geometry}

\newtheorem{theorem}{Theorem}[section]
\newtheorem{lemma}[theorem]{Lemma}
\newtheorem{proposition}[theorem]{Proposition}
\newtheorem{corollary}[theorem]{Corollary}

\newtheorem{definition}[theorem]{Definition}

\newtheorem{remark}[theorem]{Remark}

\makeatletter
\renewcommand{\paragraph}{\@startsection{paragraph}{4}%
	\z@{.3\linespacing\@plus.1\linespacing}{-\fontdimen2\font}%
	{\normalfont\itshape}}
\makeatother

\newcommand{\RR}{\mathbb{R}}
\newcommand{\CC}{\mathbb{C}}

\newcommand{\dd}{\, d}

\newcommand{\ff}{\mathfrak{f}}
\newcommand{\fm}{\mathfrak{m}}

\newcommand{\abs}[1]{\left|#1\right|}
\newcommand{\norm}[2]{\left\|#1\right\|_{#2}}

\begin{document}
	
	\title[Quadratic Beam Equation]{Long-Time Behavior for a Quadratic Beam Equation in Three Dimensions}
	
	\author{Chanjin You}
	\address{
		Department of Mathematics,
		Yale University,
		219 Prospect Street, New Haven, CT 06511, USA
	}
	\email{\href{mailto:chanjin.you@yale.edu}{chanjin.you@yale.edu}}
	
	%\date{\today}
	
	\begin{abstract}
		We consider the Cauchy problem for a quadratic beam equation in three dimensions. We establish global existence and scattering for small and localized initial data. One of the difficulties is the slow linear decay $t^{-3/4}$ at low frequencies. Another difficulty is the $++$ interaction, which has a two-dimensional space-time resonant set and exhibits no null structure. We obtain a uniform high-order energy bound using a quadratic normal-form correction, and estimate the profile in a norm with weaker spatial weights for frequencies near the resonant output sphere.					
	\end{abstract}
	
	\maketitle

    \setcounter{tocdepth}{1}
	\tableofcontents

\section{Introduction}
\label{sec:introduction}
In this paper, we are interested in the long-time behavior of small and localized solutions to
\begin{equation}\label{eq:main-cauchy-problem}
	\begin{cases}
		(i\partial_t-H(D))z
		=H(D)^{-1}
		\bigl(\lambda_1|z|^2+\lambda_2\overline z^{2}
		+\lambda_3z^2\bigr), \\
		z\rvert_{t=0} = z_0,
	\end{cases}
\end{equation}
with $\lambda_1, \lambda_2, \lambda_3 \in \CC$, where $z=z(t,x) : \mathbb{R}_{\ge 0} \times \mathbb{R}^3 \rightarrow \mathbb{C}$ and $H(\xi) = \sqrt{1+|\xi|^4}$.
This first-order equation is closely related to the quadratic beam equation. Indeed, for fixed $\lambda \in \RR$, if $u=u(t,x): \mathbb{R}_{\ge 0} \times \mathbb{R}^3 \to \mathbb{R}$ satisfies
\begin{equation}\label{eq:beam-eqn}
	\begin{cases}
		\partial_t^2u+\Delta^2u+u= \lambda u^2, \\
		u\rvert_{t=0}=u_0, \quad \partial_t u\rvert_{t=0} = u_1,
	\end{cases}
\end{equation}
then $z=u+iH(D)^{-1}\partial_tu$ satisfies \eqref{eq:main-cauchy-problem} with $\lambda_1=-\lambda/2$ and $\lambda_2=\lambda_3=-\lambda/4$.

Nonlinear beam equations are related to Euler--Bernoulli beam theory and arise in models of elastic vibrations, including those of suspension bridges and extensible beams \cite{AutuoriColasuonnoPucci2012, BoertjensHorssen2000, LazerMcKenna1990, McKennaWalter1990}.

The Cauchy theory and scattering for nonlinear beam equations of the form
\begin{equation}\label{eq:NLB}
	\partial_t^2 u + \Delta^2 u + u = F(u)
\end{equation}
on $\RR^d$ have been developed under various assumptions on $F$. 
Levandosky \cite{Levandosky1998} established linear dispersive estimates and local well-posedness in $H^2\times L^2$ for $F(u) = \lambda |u|^{p-1}u$, $\lambda \in \RR$, with $p>1$ and, when $d\ge5$, $p<1+8/(d-4)$. They also established low-energy scattering under the additional assumption $p\ge1+8/d$.
In the focusing case $F(u)=|u|^{p-1}u$, Levandosky \cite{Levandosky1998a} studied existence and stability for traveling wave solutions.
Guo--Peng--Wang \cite{GuoPengWang2008} refined the linear decay estimates and proved global existence for small data for $F(u) = |u|^p$ with $d \ge 1$, $\frac{d+4+\sqrt{d^2+24d+16}}{2d}<p<1+\frac{8}{d}$.

As a step toward large-data scattering, Levandosky--Strauss \cite{LevandoskyStrauss2000} derived a Morawetz' radial identity and proved weighted space-time bounds for defocusing nonlinearities of the form $F(u) = - |u|^{p-1} u$ in $d \ge 5$. They conjectured that all finite-energy solutions of this equation scatter when $F(u) = -|u|^{p-1} u$ with $d \ge 5$, $1+8/d < p< 1+ 8 /(d-4)$.
For sufficiently regular global solutions with spatial decay, Lin \cite{Lin2004} used this Morawetz-type identity to prove that the local energy is integrable in time and that $\|u(t) \|_{L^2(|x|\le R)}\to 0$ as $t \to \infty$ for each $R>0$ in $d >5$. Miao \cite{Miao2006} extended this conclusion to $d\ge 5$ using a different Morawetz-type identity. Both arguments apply to $F(u) = -|u|^{p-1} u$ with $p >1$.
Pausader \cite{Pausader2007} resolved the Levandosky--Strauss conjecture, establishing scattering in the energy space for $F(u) = - |u|^{p-1}u$ with $1+8/d < p <1+8/(d-4)$, $d \ge 5$. Their subsequent work \cite{Pausader2010} established scattering for $2 \le d \le 4$ and $p>1+8/d$.

For quadratic nonlinearity of the form $F(u) = u^2$, Chen \cite{Chen2021} established scattering in $8 \le d \le 11$ for radial initial data satisfying some threshold conditions.
Song \cite{Song2025} proved small data scattering for $F(u)= u^2$ in $4 \le d \le 8$. In $d=3$, scattering for small and localized initial data for \eqref{eq:main-cauchy-problem} was established in the same work, assuming that $\lambda_3 =0$. This excludes the interaction of the form $z^2$, which yields a nonempty spacetime resonant set $\mathcal{R}_{++}$. Their three dimensional result thus does not cover \eqref{eq:beam-eqn} when $\lambda \neq 0$.

In this work, we establish scattering for \eqref{eq:main-cauchy-problem} with small and localized initial data, including the case $\lambda_3 \neq 0$. This extends the result in \cite{Song2025} for the quadratic beam equation \eqref{eq:beam-eqn} to the physical dimension $d=3$.

\subsection{Main result}
We are now ready to state the main result. We write $\langle x\rangle:=(1+|x|^2)^{1/2}$.

\begin{theorem}[Global existence and scattering]
	\label{thm:main}
	Fix $\delta=10^{-2}$.  Let $N_0$ be an even integer with $N_0\geq10^3\delta^{-1}$, and set $N_1=N_0/2$.  For fixed $\lambda_1,\lambda_2,\lambda_3\in\mathbb C$, there exist constants $\varepsilon_*>0$ and $C>0$, depending only on $\delta,N_0,\lambda_1,\lambda_2,\lambda_3$, with the following property. If $z_0\in H^{N_0}(\RR^3)$ satisfies
	\[
	\varepsilon_0:=\|z_0\|_{H^{N_0}}+\|\langle x\rangle^{3/2-\delta}z_0\|_{H^{N_1+2}}\leq\varepsilon_*,
	\]
	then the Cauchy problem \eqref{eq:main-cauchy-problem} has a unique global solution $z\in C([0,\infty);H^{N_0}(\RR^3))$, satisfying
	\[
	\sup_{t\geq0}\|z(t)\|_{H^{N_0}}\leq C\varepsilon_0,
	\]
	and, for every $t\geq0$,
	\[
	\|z(t)\|_{W^{N_1,\infty}}\leq C\varepsilon_0\langle t\rangle^{-3/4+\delta/4}.
	\]
	Moreover, there exists a scattering state $f_{\infty}\in H^{N_0}$ such that
	\[
	\|z(t)-e^{-itH(D)}f_{\infty}\|_{H^{N_0}} \leq C\varepsilon_0^2\langle t\rangle^{-\delta},\qquad t\geq0.
	\]
\end{theorem}

\begin{remark}
	\label{rem:Z-scattering}
	\leavevmode
	\begin{itemize}
		\item[(1)] Set $\gamma:=\delta^3$, and let $Z$ be as in Definition~\ref{def:vector-bootstrap}. The proof also shows that the profile $f(t):=e^{itH(D)}z(t)$ belongs to $C([0,\infty);Z)$ and that $f_{\infty}\in Z$, with
		\[
		\|f(t)\|_Z\leq C\varepsilon_0,\qquad \|f(t)-f_{\infty}\|_Z\leq C\varepsilon_0^2\langle t\rangle^{-\gamma},
		\]
		for $t\geq0$.
		\item[(2)] For $t\geq0$, we also have
		\[
		\begin{gathered}
			\|\nabla z(t)\|_{W^{N_1,\infty}}\leq C\varepsilon_0\langle t\rangle^{-1+\delta/4},\qquad \|\nabla^2 z(t)\|_{W^{N_1-1,\infty}}\leq C\varepsilon_0\langle t\rangle^{-1-\delta},\\
			\|z(t)-e^{-itH(D)}f_{\infty}\|_{W^{N_1,\infty}} \leq C\varepsilon_0^2\langle t\rangle^{-3/4+\delta/4-\gamma}.
		\end{gathered}
		\]
		\item[(3)] We did not attempt to optimize the regularity assumptions or the decay and scattering rates.
	\end{itemize}
\end{remark}

Taking $\lambda_1=-\lambda/2$ and $\lambda_2=\lambda_3=-\lambda/4$, we obtain global well-posedness and scattering for the three-dimensional quadratic beam equation~\eqref{eq:beam-eqn} with small and localized initial data.

\begin{corollary}
	\label{cor:real-quadratic-beam}
	Let $\delta,N_0,N_1$ be as in Theorem~\ref{thm:main}, set $\gamma=\delta^3$, and fix $\lambda\in\RR$. There exist constants $\varepsilon_*>0$ and $C>0$, depending only on $\lambda,\delta,N_0$, with the following property. If the real-valued initial data $u_0,u_1$ satisfy
	\[
	\bar{\varepsilon}_0:=\|u_0\|_{H^{N_0}}+\|u_1\|_{H^{N_0-2}}+\|\langle x\rangle^{3/2-\delta}u_0\|_{H^{N_1+2}}+\|\langle x\rangle^{3/2-\delta}u_1\|_{H^{N_1}}\leq\varepsilon_*,
	\]
	then \eqref{eq:beam-eqn} has a unique global solution
	$
	u\in C([0,\infty);H^{N_0})\cap C^1([0,\infty);H^{N_0-2})
	$
	satisfying
	\[
	\sup_{t\geq0}\bigl(\|u(t)\|_{H^{N_0}}+\|\partial_tu(t)\|_{H^{N_0-2}}\bigr) \leq C\bar{\varepsilon}_0,
	\]
	and, for every $t\geq0$,
	\[
	\|u(t)\|_{W^{N_1,\infty}}+\|\partial_tu(t)\|_{W^{N_1-2,\infty}} \leq C\bar{\varepsilon}_0\langle t\rangle^{-3/4+\delta/4}.
	\]
	Moreover, there exists a real-valued solution $v$ of the linear beam equation
	\[
	\partial_t^2v+\Delta^2v+v=0
	\]
	such that, for every $t\geq0$,
	\[
	\begin{aligned}
		\|u(t)-v(t)\|_{H^{N_0}}+\|\partial_tu(t)-\partial_tv(t)\|_{H^{N_0-2}} &\leq C\bar{\varepsilon}_0^2\langle t\rangle^{-\delta},\\
		\|u(t)-v(t)\|_{W^{N_1,\infty}}+\|\partial_tu(t)-\partial_tv(t)\|_{W^{N_1-2,\infty}} &\leq C\bar{\varepsilon}_0^2\langle t\rangle^{-3/4+\delta/4-\gamma}.
	\end{aligned}
	\]
\end{corollary}

\begin{proof}
	Set $z_0=u_0+iH(D)^{-1}u_1$. For $|\beta|\leq2$, we have $(i\xi)^\beta/H(\xi)\in W^{2,\infty}_\xi$. Thus, by Plancherel, interpolation, and the product rule,
	\[
	\|\langle x\rangle^{3/2-\delta}H(D)^{-1}u_1\|_{H^{N_1+2}} \lesssim \|\langle x\rangle^{3/2-\delta}u_1\|_{H^{N_1}}.
	\]
	Hence $\varepsilon_0\lesssim\bar{\varepsilon}_0$. We apply Theorem~\ref{thm:main} with $\lambda_1=-\lambda/2$ and $\lambda_2=\lambda_3=-\lambda/4$, and set
	\[
	u=\operatorname{Re}z,\qquad v=\operatorname{Re}(e^{-itH(D)}f_{\infty}).
	\]
	Since $H(\xi)-|\xi|^2\in H^2_\xi$, its inverse Fourier transform belongs to $L^1$. Hence
	\[
	\|H(D)g\|_{W^{N_1-2,\infty}}\lesssim\|g\|_{W^{N_1,\infty}}.
	\]
	The conclusion follows from Theorem~\ref{thm:main} and Remark~\ref{rem:Z-scattering}\textup{(2)}, using $\partial_tu=H(D)\operatorname{Im}z$.
\end{proof}

\begin{remark}
	\label{rem:real-beam-derivatives}
	By Remark~\ref{rem:Z-scattering}(2) and the proof of Corollary~\ref{cor:real-quadratic-beam}, we have, for $t\geq0$,
	\[
	\begin{aligned}
		\|\nabla u(t)\|_{W^{N_1,\infty}}+\|\nabla\partial_tu(t)\|_{W^{N_1-2,\infty}} &\leq C\bar\varepsilon_0\langle t\rangle^{-1+\delta/4},\\
		\|\nabla^2u(t)\|_{W^{N_1-1,\infty}}+\|\nabla^2\partial_tu(t)\|_{W^{N_1-3,\infty}} &\leq C\bar\varepsilon_0\langle t\rangle^{-1-\delta}.
	\end{aligned}
	\]
\end{remark}

\subsection{Overview of the proof}
Our proof is based on the space-time resonance method. We use a bootstrap argument using high-order energy estimates and bounds for the profile. One of the main difficulties is the quartic behavior of $H(\xi)-1$ near the origin, which leads to slow decay. Another difficulty is the large space-time resonant set arising from the $z^2$ interaction, which has no null structure.

\subsubsection*{Space-time resonance}
The space-time resonance method was developed independently by Germain--Masmoudi--Shatah \cite{GermainMasmoudiShatah2009} and Gustafson--Nakanishi--Tsai \cite{GustafsonNakanishiTsai2009}. The method analyzes the Duhamel formula in Fourier space, using integration by parts in time or frequency away from the corresponding resonant sets.
These methods were further refined using spatial and frequency localizations, and norms adapted to the resonant geometry, see \cite{IonescuPausader2014,GuoIonescuPausader2016,DengIonescuPausader2017,DengIonescuPausaderPusateri2017,IonescuLie2018}.

Consider the profile $f(t) = e^{itH(D)}z(t)$. With $f^{+} = f$ and $f^{-}= \overline{f}$, the quadratic terms in the Duhamel's formula for the profile contain $e^{is\Phi_{\mu\nu}}$, where
\[
	\Phi_{\mu\nu}(\xi,\eta) = H(\xi) - \mu H(\xi-\eta) - \nu H(\eta), \qquad \mu,\nu \in \{ + , -\}.
\]

The time resonant set is defined by $\{(\xi,\eta): \Phi_{\mu\nu} =0\}$. Away from this set, integration by parts in $s$ introduces $\Phi_{\mu\nu}^{-1}$, and replaces the quadratic time integral by quadratic boundary terms and cubic time integrals. This can be also viewed as the normal-form method of Shatah \cite{Shatah1985}.

The space resonant set is defined by $\{ (\xi,\eta): \nabla_\eta \Phi_{\mu\nu} (\xi,\eta) =0 \}$. Away from this set, integration by parts in $\eta$ produces a factor $s^{-1}$, with Fourier derivatives on the input profiles. We estimate these derivatives using the spatial localization of the inputs.

The space-time resonant set is the intersection of the time and space resonant sets. The difficult part is to estimate interactions where both $|\Phi_{\mu\nu}|$ and $|\nabla_{\eta}\Phi_{\mu\nu}|$ are small.

\subsubsection*{Energy estimate.}
The difficulty in bounding $\|z(t)\|_{H^{N_0}}$ comes from the low frequencies. Indeed,
\[
H(\xi)=1+\frac12|\xi|^4+O(|\xi|^8) \quad\text{for }|\xi|\ll1, \qquad H(\xi)\approx|\xi|^2 \quad\text{for }|\xi|\gtrsim1.
\]
Thus the linear flow decays in $L^\infty$ like $t^{-3/4}$ at low frequencies and like $t^{-3/2}$ at frequencies bounded away from zero for $L^1$ data. The former decay is not integrable in time, and the direct energy estimate for the quadratic terms uses only one factor in $L^\infty$.

By Lemma~\ref{lem:phase-gap}, $|\Phi_{\mu\nu}|\gtrsim1$ whenever $|\xi-\eta|\,|\eta|\ll1$. We use a quadratic normal-form correction in this region.

If $|\eta|\ll1$, then the support of the remaining quadratic terms implies $|\xi|\approx|\xi-\eta|\gtrsim|\eta|^{-1}$. Hence
\[
H(\xi)^{-1}\lesssim|\xi-\eta|^{-2}\lesssim|\eta|^2.
\]
At $|\eta|\approx t^{-1/4}$, we thus gain a factor of $t^{-1/2}$. Under the bootstrap assumption~\eqref{eq:bootstrap-assumption}, the linear estimates imply, for $|\alpha|\leq N_1$,
\[
\sum_{k>k_{\mathrm{lo}}}\|P_k\partial^\alpha z(t)\|_{L^\infty}+\sum_{k\leq k_{\mathrm{lo}}}2^{2k}\|P_k\partial^\alpha z(t)\|_{L^\infty}\lesssim\varepsilon_1\langle t\rangle^{-1-\delta}.
\]
Thus the coefficient $A(t)$ in \eqref{eq:energy-coefficient} is integrable in time. For the cubic terms, we obtain integrable decay by putting two factors in $L^\infty$. These estimates imply a uniform $H^{N_0}$ bound.

\subsubsection*{Resonance geometry and the $Z$-norm.}
Only the $++$ interaction has space--time resonances. As observed by Song~\cite{Song2025}, $\Phi_{++}$ and $\nabla_\eta\Phi_{++}$ vanish simultaneously on the sphere
\[
\mathcal R_{++} =\{(\xi,\eta):|\xi|=\sqrt2,\ \eta=\xi/2\}.
\]
Thus the two inputs have magnitude $1/\sqrt2$, and the output has magnitude $\sqrt2$. For related space--time resonant geometries, see~\cite{Germain2011,IonescuPausader2014,GuoIonescuPausader2016,IonescuLie2018,You2026,DengIonescuPausaderPusateri2017,Zhu2025}.

For $\lambda_3\neq0$, the quadratic multiplier $\lambda_3/H(\xi)$ is nonzero on $\mathcal R_{++}$, so there is no null-form cancellation at resonance. Moreover, the phase gradient in $\xi$ does not vanish there:
\[
\nabla_\xi\Phi_{++}(\sqrt2\,\omega,\omega/\sqrt2) =\frac{3\sqrt2}{\sqrt5}\,\omega, \qquad \omega\in S^2.
\]
By Plancherel, $\|xf\|_{L^2}\approx\|\nabla_\xi\widehat f\|_{L^2}$. At resonance, differentiating $e^{is\Phi_{++}}$ in $\xi$ costs a factor of $s$. To see the effect on the limiting profile, consider a smooth amplitude supported near $\mathcal R_{++}$ and nonzero at some point of this set (see also~\cite{BernicotGermain2014}). Set $p(\xi):=H(\xi)-2H(\xi/2)$. By stationary phase at $\eta=\xi/2$, the leading term is $s^{-3/2}e^{isp(\xi)}$, up to a smooth factor depending on $\xi$. We then use the asymptotic~expansion
\[
\int_1^\infty s^{-3/2}e^{isp(\xi)}\dd s =2+c_\pm|p(\xi)|^{1/2}+O(|p(\xi)|),\qquad p(\xi)\to0^\pm.
\]
Here $c_\pm\neq0$, and the remainder is smooth in $p$. Since $p$ has a simple radial zero at $|\xi|=\sqrt2$, the gradient of the Fourier transform of the limiting bilinear term has size $\bigl||\xi|-\sqrt2\bigr|^{-1/2}$ near each point of the resonant output sphere at which the leading coefficient is nonzero. Thus, by Plancherel, the limiting bilinear term need not belong to $L^2(\RR^3,|x|^2\dd x)$. We use the spatial exponent $1-\delta$ near the resonant output sphere and $1+\delta$ away from it.

The $Z$-norm in Definition~\ref{def:vector-bootstrap} measures spatial localization of the profile and of its derivatives through order $N_1$. The operator $Q_{jk}$ first localizes to frequency scale $2^k$ and then to spatial scale $2^j$. We further decompose $Q_{jk}f$ according to the distance from the sphere $|\xi|=\sqrt2$ using the Fourier multipliers $A_n^{(j)}$. For $1\leq n\leq j$, they select distances approximately $2^{-n}$. $A_0^{(j)}$ localizes away from a fixed neighborhood of the sphere, while $A_{j+1}^{(j)}$ localizes to distances $\lesssim2^{-j}$. We measure each spatially localized piece using the norm
\[
\|g\|_{B_j} :=\sup_{0\leq n\leq j+1} 2^{(1+\delta)j-2\delta n}\|A_n^{(j)}g\|_{L^2}.
\]
The factor $2^{-2\delta n}$ allows weaker spatial localization for frequency pieces closer to the resonant sphere.

We define
\[
\|g\|_{Z_1}:=\sup_{(k,j)\in\mathcal J} 2^{2k_+-(1/2-2\delta)k_-}\|Q_{jk}g\|_{B_j}, \qquad \|f\|_Z:=\sum_{|\alpha|\leq N_1}\|\partial^\alpha f\|_{Z_1}.
\]
For related localized norms, see~\cite{IonescuPausader2014,DengIonescuPausaderPusateri2017,IonescuLie2018}.
The low-frequency weight in $Z_1$ is chosen to obtain almost optimal pointwise decay. Indeed, under the bootstrap assumption~\eqref{eq:bootstrap-assumption}, we have $\|P_k f(t)\|_{L^2}\lesssim\varepsilon_1 2^{(3/2-\delta)k}$ for $k\leq0$. Thus, by Bernstein's inequality, for $t\geq1$,
\[
\sum_{2^k\leq t^{-1/4}}\|P_k z(t)\|_{L^\infty} \lesssim\varepsilon_1\sum_{2^k\leq t^{-1/4}}2^{(3-\delta)k} \lesssim\varepsilon_1 t^{-3/4+\delta/4}.
\]
For $2^k>t^{-1/4}$, we obtain the same bound using dispersion, as in the proof of Proposition~\ref{prop:linear-decay}.

\subsubsection*{Bilinear estimates in the $Z$-norm.}
At large modulation, we integrate by parts in time. For the resulting quadratic terms, we apply Bernstein's inequality to the output to compensate for part of the low-frequency weight in $Z$. When the time derivative falls on either input, we obtain a cubic term. By the $L^4$ decay of $z$, we have
\[
\|\partial_t f(t)\|_{L^2}\lesssim \|z(t)\|_{L^4}^2 \lesssim \varepsilon_1^2\langle t\rangle^{-9/8+\delta/2}.
\]
This bound is integrable in time, but it does not suffice to absorb the spatial weight in $Z$. We therefore use approximate finite speed of propagation to restrict the spatial scale of the output and combine the frequency-localized bounds for $\partial_t f$ and the other input.

At small modulation, the $--$ interaction does not contribute, since $\Phi_{--}\geq3$. If one input is localized at a large spatial scale, we combine its spatial decay with the time decay of the other. When both spatial scales are small, we integrate by parts in $\eta$ away from the space resonant set. For the $+-$ and $-+$ interactions, the frequency restrictions obtained from the high-order Sobolev bound allow us to treat the entire contribution in this way.

It remains to consider the $++$ interaction near $\mathcal R_{++}$. Both input frequencies are then close to the sphere of radius $1/\sqrt2$, away from the resonant output sphere. Hence we can use the stronger spatial weight for both inputs. For related uses of this separation, see~\cite{Germain2011,GermainMasmoudi2014,DengIonescuPausader2017,DengIonescuPausaderPusateri2017,You2026}. Writing $\xi=r\omega$, we factor out $e^{isp(r\omega)}$ and take the Fourier transform in $s$. Since $p(r\omega)$ has a simple zero at $r=\sqrt2$, we may change variables from $r$ to $-p(r\omega)$. We control the radial dependence of the amplitude by the one-dimensional Sobolev inequality in $r$ and then apply Plancherel in $s$ to obtain the almost orthogonality estimate~\eqref{eq:resonant-time-orthogonality}.

For each pair of input spatial scales, we distinguish two ranges of modulation. At the lowest modulations, where division by $\Phi_{++}$ would be too costly, we apply this estimate directly. At higher modulations, we integrate by parts in $s$ and again use almost orthogonality in time for the terms containing $\partial_s f$. In this range, $|\Phi_{++}|\approx2^l$ and $|\eta-\xi/2|^2\lesssim2^l$. Taylor's formula then implies $|p(\xi)|\lesssim2^l$, so $|r-\sqrt2|\lesssim2^l$. For the boundary term and the integral in which the derivative falls on the time cutoff, we gain $2^{l/2}$ by estimating the amplitude in $L^\infty_rL^2_\omega$ and integrating over this interval in $r$.

\subsection*{Organization}
In Section~\ref{sec:setup}, we describe the resonant sets and introduce the dyadic decompositions and bootstrap norms. Section~\ref{sec:linear-sources} contains the preliminary bilinear estimates and the proof of the linear decay estimates. We prove the uniform energy estimate in Section~\ref{sec:energy}. In Section~\ref{sec:nonlinear-setup}, we reduce the nonlinear profile estimate to a dyadic bilinear estimate and bound $\partial_s f$. In Section~\ref{sec:common-estimates}, we use the high Sobolev regularity and approximate finite speed of propagation to restrict the input frequencies and the spatial scale of the output. We treat large and small modulation in Sections~\ref{sec:large-modulation} and~\ref{sec:resonant-estimates}, respectively. Finally, in Section~\ref{sec:closure}, we close the bootstrap argument and prove global~existence~and~scattering.

\section{Resonance geometry and bootstrap norms}
\label{sec:setup}

\paragraph{Notation.}
The Fourier transform and its inverse are
\[
\mathcal{F}g(\xi)=\widehat g(\xi)=(2\pi)^{-d}\int_{\RR^d}e^{-i x\cdot\xi}g(x)\dd x, \qquad g(x)=\int_{\RR^d}e^{i x\cdot\xi}\widehat g(\xi)\dd\xi.
\]

For $r\in\RR$, we write $r_+:=\max(r,0)$ and $r_-:=\min(r,0)$. We often write $\mu,\nu=\pm$ instead of $\mu,\nu\in\{+,-\}$. Also, the signs $+$ and $-$ are sometimes identified with $+1$ and $-1$.

For nonnegative $A,B$, we write $A\lesssim B$ if $A\leq CB$, and $A\approx B$ if both $A\lesssim B$ and $B\lesssim A$. Implicit constants may depend on $N_0$, $\delta$, other fixed parameters, coefficients of the equation, and cutoffs. Subscripts indicate additional dependence of the implicit constants, as in $A\lesssim_M B$. Unless stated otherwise, they are uniform in the sign indices and independent of $T$ and the dyadic indices. In Section~\ref{sec:linear-sources}, they may also depend on the constants in the stated assumptions.

\subsection{Equation and resonance geometry}
\label{sec:basic}

\subsubsection{Equation, profile, and phases}

In three dimensions, let
\begin{equation*}
	H(\xi):=\sqrt{1+|\xi|^4}.
\end{equation*}
Up to rescaling, the dispersion relation is the same as in~\cite{You2026a}. We also write $H$ for the Fourier multiplier $H(D)$.  In this notation, \eqref{eq:main-cauchy-problem} becomes
\begin{equation}
	(i\partial_t-H)z =H^{-1} \left( \lambda_1|z|^2 +\lambda_2\overline z\,\overline z +\lambda_3zz \right).
	\label{eq:equation}
\end{equation}
Define the profile by
\begin{equation*}
	f(t):=e^{i tH}z(t).
\end{equation*}
We write $f^+=f$, $f^-=\overline f$, $z^+=z$, and $z^-=\overline z$. Then $z^\pm(s)=e^{\mp isH}f^\pm(s)$. For $\mu,\nu=\pm$, define the phases
\[
\Phi_{\mu\nu}(\xi,\eta) :=H(\xi) -\mu H(\xi-\eta) -\nu H(\eta).
\]

With $c_{++}=\lambda_3$, $c_{--}=\lambda_2$, and $c_{+-}=c_{-+}=\lambda_1/2$, the profile equation is
\begin{equation}
	\partial_t\widehat f(t,\xi) =-i H^{-1}(\xi)\sum_{\mu,\nu=\pm} c_{\mu\nu} \int_{\RR^3}e^{i t\Phi_{\mu\nu}(\xi,\eta)} \widehat f^{\mu}(t,\xi-\eta) \widehat f^{\nu}(t,\eta)\dd\eta.
	\label{eq:profile-equation}
\end{equation}
In bilinear expressions, the frequency indices $k,k_1,k_2$ correspond to $\xi,\xi-\eta,\eta$, respectively.

\subsubsection{Derivatives of the dispersion relation}

For $h(r):=\sqrt{1+r^4}$, we have
\begin{equation}
	h'(r)=\frac{2r^3}{\sqrt{1+r^4}}, \qquad \nabla H(\zeta) =\frac{2|\zeta|^2\zeta}{\sqrt{1+|\zeta|^4}}.
	\label{eq:group-velocity}
\end{equation}
For $r=|\zeta|>0$, we get
\[
D^2H(\zeta) =h''(r)\frac{\zeta\otimes\zeta}{r^2} +\frac{h'(r)}r\left(I-\frac{\zeta\otimes\zeta}{r^2}\right).
\]
The radial eigenvalue and the tangential eigenvalue (of multiplicity two) are
\begin{equation}
	h''(r) =\frac{2r^2(3+r^4)}{(1+r^4)^{3/2}}, \qquad \frac{h'(r)}r =\frac{2r^2}{\sqrt{1+r^4}}.
	\label{eq:hessian-eigenvalues}
\end{equation}
Both eigenvalues vanish at $r=0$.  In particular, the Hessian is positive definite away from the origin, and
\begin{equation}
	\left|\nabla H(\zeta)\right| \approx
	\begin{cases}
		|\zeta|^3,&|\zeta|\leq1,\\
		|\zeta|,&|\zeta|\geq1,
	\end{cases}
	\qquad \norm{D^2H(\zeta)}{} \approx \frac{|\zeta|^2}{\sqrt{1+|\zeta|^4}}.
	\label{eq:velocity-hessian-sizes}
\end{equation}

\subsubsection{Time, space, and space--time resonant sets}
\label{subsec:resonance-geometry}

We define the time, space, and space--time resonant sets by
\[
\mathcal T_{\mu\nu} :=\{\Phi_{\mu\nu}=0\}, \qquad \mathcal S_{\mu\nu} :=\{\nabla_\eta\Phi_{\mu\nu}=0\}, \qquad \mathcal R_{\mu\nu} :=\mathcal T_{\mu\nu}\cap\mathcal S_{\mu\nu}.
\]
The phase derivatives are
\begin{align}
	\nabla_\xi\Phi_{\mu\nu} &=\nabla H(\xi) -\mu\nabla H(\xi-\eta),                       \label{eq:xi-phase-gradient}\\
	\nabla_\eta\Phi_{\mu\nu} &=\mu\nabla H(\xi-\eta) -\nu\nabla H(\eta).                             \label{eq:eta-phase-gradient}
\end{align}

Since $\nabla H$ is odd and injective, we have
\begin{align*}
	\mathcal S_{++} =\mathcal S_{--} &=\{(\xi,\eta):\eta=\xi/2\},\\
	\mathcal S_{+-} &=\{(\xi,\eta):\xi=0\}.
\end{align*}
Since $\Phi_{--}\geq3$, we have $\mathcal T_{--}=\mathcal R_{--}=\varnothing$.  On $\mathcal S_{+-}$, $\Phi_{+-}(0,\eta)=1$.  Hence $\mathcal R_{+-}=\varnothing$, even though $\mathcal T_{+-}$ is nonempty.  The $-+$ case follows by exchanging the inputs.

On $\mathcal S_{++}$, the time-resonance equation is
\[
H(\xi)=2H(\xi/2),
\]
which gives $|\xi|^4=4$.  Consequently,
\begin{equation}
	\mathcal R_{++} =\{(\xi,\eta):|\xi|=\sqrt2,\ \eta=\xi/2\}.
	\label{eq:resonant-set}
\end{equation}
The output and input projections of the resonant set are
\begin{equation}
	\pi_\xi\mathcal R_{++} =\{|\xi|=\sqrt2\}, \qquad \pi_\eta\mathcal R_{++} =\pi_{\xi-\eta}\mathcal R_{++} =\{|\eta|=2^{-1/2}\}.
	\label{eq:resonant-projections}
\end{equation}
By \eqref{eq:hessian-eigenvalues}, the Hessian $D_\eta^2\Phi_{++}(\xi,\xi/2)=-2D^2H(\xi/2)$ is negative definite on $\mathcal R_{++}$.

The restriction of the phase to the space-resonant set is
\[
p(\xi):=\Phi_{++}(\xi,\xi/2) =H(\xi)-2H(\xi/2).
\]
Writing $\xi=r\omega$, $|\omega|=1$, we obtain
\[
p(r\omega)=h(r)-2h(r/2),\qquad \left.\frac{d}{dr}p(r\omega)\right|_{r=\sqrt2} =h'(\sqrt2)-h'(2^{-1/2}) =\frac{3\sqrt2}{\sqrt5}\neq0.
\]
Thus $p$ has a simple radial zero on $|\xi|=\sqrt2$.

If one of the frequencies $\xi,\eta,\xi-\eta$ vanishes, then $|\Phi_{\mu\nu}|\geq1$, since $H(0)=1$. More generally, we have the following lower bound. See also Song~\cite{Song2025}.

\begin{lemma}
	\label{lem:phase-gap}
	Let $\mu,\nu=\pm$, and order $|\xi|,|\eta|,|\xi-\eta|$ as $r_1\leq r_2\leq r_3$.  Then
	\[
	\left|\Phi_{\mu\nu}(\xi,\eta)\right|\geq1-2r_1r_3.
	\]
	In particular, $r_1r_3\leq1/4$ implies $|\Phi_{\mu\nu}|\geq1/2$, and $\Phi_{\mu\nu}=0$ implies $r_1r_3\geq1/2$.
\end{lemma}

\begin{proof}
	Since $r_3-r_2\leq r_1$ and $h'(r)\leq2r$, we have $h(r_3)-h(r_2)\leq2r_1r_3$. Thus, as in \cite[Lemma~2.1]{You2026a},
	\[
	|\Phi_{\mu\nu}|\geq h(r_1)-\big(h(r_3)-h(r_2)\big)\geq1-2r_1r_3.
	\]
\end{proof}

\subsection{Dyadic frequency and spatial localization}
\label{subsec:dyadic-localization}

\subsubsection{Littlewood--Paley projections}

Let $\varphi:\RR\to[0,1]$ be smooth and even, equal to one on $[-1,1]$, supported in $[-2,2]$, and nonincreasing on $[0,\infty)$. We use the same notation for its radial extension. For $k\in\mathbb Z$, set
\[
\varphi_{\leq k}(x):=\varphi(2^{-k}|x|), \qquad\varphi_k:=\varphi_{\leq k}-\varphi_{\leq k-1}.
\]
For any interval $I\subseteq\RR$, we define
\[
\varphi_I(x):=\sum_{k\in I\cap\mathbb Z}\varphi_k(x),\qquad x\neq0,
\]
and extend $\varphi_I$ to $x=0$ by continuity. In particular, for $c\in\RR$, we use $\varphi_{\leq c}=\varphi_{(-\infty,c]}$, $\varphi_{<c}=\varphi_{(-\infty,c)}$, $\varphi_{\geq c}=\varphi_{[c,\infty)}$, and $\varphi_{>c}=\varphi_{(c,\infty)}$. We define the Littlewood--Paley projections as $P_k:=\varphi_k(D)$ and write $P_I=\varphi_I(D)$.

For a frequency triple $(k,k_1,k_2)$, its frequency support is the set where
\[
\varphi_{[k-4,k+4]}(\xi)\varphi_{[k_1-4,k_1+4]}(\xi-\eta) \varphi_{[k_2-4,k_2+4]}(\eta)\neq0.
\]
The input frequency supports are those of the cutoffs in $\xi-\eta$ and $\eta$. On this support, we have
\begin{equation}
	k\leq\max(k_1,k_2)+10,\qquad |k_1-k_2|>10 \ \Longrightarrow\ |k-\max(k_1,k_2)|\leq 10.
	\label{eq:dyadic-support-relations}
\end{equation}
In the bilinear estimates below, we consider only triples $(k,k_1,k_2)$ with nonempty frequency support.

Choose integers $k_{\mathrm{lo}}\ll-1$ and $k_{\mathrm{hi}}\gg1$ with $k_{\mathrm{lo}}+10<0$. For any $g$, define the three frequency components by
\begin{equation}
	g^{\mathrm{lo}}:=P_{\leq k_{\mathrm{lo}}}g,\qquad g^{\mathrm{med}}:=(P_{\leq k_{\mathrm{hi}}}-P_{\leq k_{\mathrm{lo}}})g,\qquad g^{\mathrm{hi}}:=(I-P_{\leq k_{\mathrm{hi}}})g.
	\label{eq:fixed-low-high-split}
\end{equation}
Thus $g=g^{\mathrm{lo}}+g^{\mathrm{med}}+g^{\mathrm{hi}}$.

\subsubsection{Spatial localization}

For integers $a<b$ and $j\in[a,b]\cap\mathbb Z$, define
\[
\varphi_j^{[a,b]}(x):=
\begin{cases}
	\varphi_j(x),&a<j<b,\\
	\varphi_{\leq a}(x),&j=a,\\
	\varphi_{\geq b}(x),&j=b.
\end{cases}
\]
Let
\[
\mathcal J :=\{(k,j)\in\mathbb Z\times\mathbb Z_{\geq0}:k+j\geq0\} =\{(k,j)\in\mathbb Z^2:j\geq(-k)_+\}.
\]
For $(k,j)\in\mathcal J$, set
\[
\widetilde\varphi_j^{(k)}(x):=
\begin{cases}
	\varphi_{\leq (-k)_+}(x),&j=(-k)_+,\\
	\varphi_j(x),&j>(-k)_+.
\end{cases}
\]
For $j=(-k)_+$, the cutoff is supported in $|x|\lesssim2^j$; for $j>(-k)_+$, it is supported in the annulus $|x|\approx2^j$. These cutoffs form a spatial partition of unity:
\[
\sum_{j\geq(-k)_+}\widetilde\varphi_j^{(k)}(x)=1, \qquad k\in\mathbb Z.
\]
For any $g$ and $(k,j)\in\mathcal J$, define $Q_{jk}g:=\widetilde\varphi_j^{(k)}P_kg$ and $g_{j,k}:=P_{[k-2,k+2]}Q_{jk}g$. We have $\norm{Q_{jk}g}{L^2}\leq\norm g{L^2}$. The atom $Q_{jk}g$ is supported in $|x|\lesssim2^j$, while $g_{j,k}$ has Fourier support in $|\xi|\approx2^k$. For a profile $f$, we have
\[
\sum_{j\geq (-k)_+}Q_{jk}f=P_kf, \qquad \sum_{j\geq (-k)_+}f_{j,k}=P_kf.
\]
For fixed $k$, we write $\sum_j$ for $\sum_{j\geq(-k)_+}$.

For every integer $q\geq0$, we have
\begin{equation}
	\norm{\nabla_\xi^q\widehat{Q_{jk}g}}{L^2} +\norm{\nabla_\xi^q\widehat g_{j,k}}{L^2} \lesssim_q2^{qj}\norm{Q_{jk}g}{L^2}.
	\label{eq:reprojected-atom-bounds}
\end{equation}

\subsection{Profile and bootstrap norms}
\label{subsec:profile-bootstrap-norms}

\subsubsection{Atomic and profile norms}

By \eqref{eq:resonant-projections}, the distance to the resonant output sphere is $\bigl|\abs\xi-\sqrt2\bigr|$.  The neighborhood $\bigl||\xi|-\sqrt2\bigr|\leq2^{-9}$ of this sphere is disjoint from the resonant input sphere $\{|\xi|=2^{-1/2}\}$.  For $n\in\mathbb Z$, define the Fourier multipliers localizing according to distance from the resonant output sphere by
\[
\widehat{A_{n}g}(\xi) :=\varphi_{-n}\!\left( 2^{10}(\abs\xi-\sqrt2)\right)\widehat g(\xi).
\]
For an interval $I\subseteq\RR$ and $B\in\RR$, write
\[
A_{I}:=\sum_{n\in I\cap\mathbb Z}A_{n},\qquad A_{\leq B}:=A_{(-\infty,B]},\qquad A_{\geq B}:=A_{[B,\infty)}.
\]
For $n\in\mathbb Z$, $A_{\geq n}$ localizes to $\bigl||\xi|-\sqrt2\bigr|\lesssim2^{-n-10}$, since
\[
\widehat{A_{\geq n}g}(\xi)=\varphi\big(2^{n+10}(|\xi|-\sqrt2)\big)\widehat g(\xi).
\]
For $j\in\mathbb Z_{\geq0}$, set
\[
A_0^{(j)}:=A_{\leq0},\qquad A_n^{(j)}:=A_n\quad(1\leq n\leq j),\qquad A_{j+1}^{(j)}:=A_{\geq j+1}.
\]
Then $A_{\leq0}=I-A_{\geq1}$ and $\sum_{n=0}^{j+1}A_n^{(j)}=I$. For $1\leq n\leq j$, $A_n^{(j)}$ localizes to $\bigl|\abs\xi-\sqrt2\bigr|\approx2^{-n-10}$, while $A_{j+1}^{(j)}$ localizes to $\bigl|\abs\xi-\sqrt2\bigr|\lesssim2^{-j-10}$.

\begin{definition}[The $Z$-norm]
	\label{def:vector-bootstrap}
	For $j\in\mathbb Z_{\geq0}$, define
	\begin{equation}
		\norm g{B_j} :=\sup_{0\leq n\leq j+1} 2^{(1+\delta)j-2\delta n} \norm{A_{n}^{(j)}g}{L^2}.
		\label{eq:distance-Bj}
	\end{equation}
	Then define
	\begin{equation}
		\norm g{Z_1} :=\sup_{(k,j)\in\mathcal J}2^{2k_+-(1/2-2\delta)k_-}\norm{Q_{jk}g}{B_j}.
		\label{eq:distance-Z}
	\end{equation}
	Finally, define
	\begin{equation}
		\norm{g}{Z}:=\sum_{|\alpha|\leq N_1}\norm{\partial^\alpha g}{Z_1}.
		\label{eq:Z-norm}
	\end{equation}
	The corresponding Banach spaces are
	\[
	Z_1:=\{g\in L^2(\RR^3):\|g\|_{Z_1}<\infty\},\qquad Z:=\{g\in L^2(\RR^3):\|g\|_Z<\infty\}.
	\]
\end{definition}

Both spaces are continuously embedded in $L^2$.
For every $g$ and $(k,j)\in\mathcal J$, we have
\begin{equation}
	2^{2k_+-(1/2-2\delta)k_-}\norm{Q_{jk}g}{B_j} \lesssim 2^{2k_+-(1/2-2\delta)k_-+(1+\delta)j}\norm{Q_{jk}g}{L^2}.
	\label{eq:strong-output-bound}
\end{equation}
The initial-data norm in Theorem~\ref{thm:main} controls the profile norms. More precisely, we have
\begin{equation}
	\begin{aligned}
		\|g\|_{Z_1}\lesssim\|\langle x\rangle^{3/2-\delta}g\|_{H^2},\qquad
		\|g\|_Z\lesssim\|\langle x\rangle^{3/2-\delta}g\|_{H^{N_1+2}}.
	\end{aligned}
	\label{eq:weighted-profile-norms}
\end{equation}
For $j\geq1$, $x\in\operatorname{supp}\widetilde\varphi_j^{(k)}$, and $|y|<2^{j-2}$, the kernel of $2^{2k_+}P_k(1-\Delta)^{-1}$ is bounded by
\[
C2^{3k}(1+2^k|x-y|)^{-4}\lesssim 2^{-3j},
\]
since either $j=-k$ or $|x-y|\geq2^{j-2}$. Thus, by Cauchy--Schwarz and the uniform $L^2$ bound for this operator,
\[
\begin{aligned}
	2^{2k_+}\|Q_{jk}g\|_{L^2} &\lesssim \|(1-\Delta)g\|_{L^2(|x|\geq2^{j-2})}
	+2^{-3j/2}\|(1-\Delta)g\|_{L^1(|x|<2^{j-2})}\\
	&\lesssim 2^{-(3/2-\delta)j}\|\langle x\rangle^{3/2-\delta}g\|_{H^2}.
\end{aligned}
\]
The case $j=0$ follows from Plancherel. Applying this estimate to $\partial^\alpha g$ and using \eqref{eq:strong-output-bound}, the product rule, and $-k_-\leq j$, we obtain \eqref{eq:weighted-profile-norms}.

\subsubsection{Parameters}
\label{subsec:parameters}

Fix $\delta=10^{-2}$, and let $N_0,N_1$ be as in Theorem~\ref{thm:main}. Set $\vartheta_0:=\delta^2$ and
\begin{equation}
	N:=4\delta^{-2},\qquad N_\xi:=10\delta^{-2},\qquad \gamma=\delta^3.
	\label{eq:output-parameters}
\end{equation}
The regularity assumptions imply
\begin{equation}
	N\leq N_0-N_1.
	\label{eq:vector-orders}
\end{equation}
We choose a sufficiently large integer $C_2$ and then take $M_0\geq 2C_2$ sufficiently large.

\subsubsection{Bootstrap proposition}
\label{subsec:vector-bootstrap}

\begin{proposition}
	\label{prop:bootstrap}
	Let $N_0,N_1$ be as in Theorem~\ref{thm:main}. There is a constant $C\geq1$, depending only on the fixed parameters and the coefficients of the equation, with the following property.  Let $z$ be a smooth solution on $[0,T]$ with $z(0)=z_0$, and set $f(t)=e^{i tH}z(t)$.  Suppose
	\begin{equation}
		\norm{z_0}{H^{N_0}}+\norm{z_0}{Z}\leq\varepsilon_0,
		\label{eq:initial-data}
	\end{equation}
	and, for every $t\in[0,T]$,
	\begin{equation}
		\norm{z(t)}{H^{N_0}}+\norm{f(t)}{Z} \leq\varepsilon_1\leq1.
		\label{eq:bootstrap-assumption}
	\end{equation}
	Then, for every $t\in[0,T]$,
	\begin{equation}
		\norm{z(t)}{H^{N_0}}+\norm{f(t)}{Z} \leq C\varepsilon_0+C\varepsilon_1^2.
		\label{eq:bootstrap-improvement}
	\end{equation}
\end{proposition}
The proof is given in Section~\ref{sec:closure}.
In the proofs, $W=\partial_{a_1}\cdots\partial_{a_r}$ denotes a product of $r\geq0$ spatial derivatives, and we write $|W|=r$. Since $W$ commutes with $H(D)$, we have $Wf(s)=e^{isH}Wz(s)$. For $|W|\leq N_1$, the definition of $Z$ and unitarity of $e^{isH}$ give
\begin{equation}
	\norm{Wf(s)}{Z_1}\lesssim\norm{f(s)}{Z},\qquad \norm{Wf(s)}{H^{N_0-|W|}} \lesssim\norm{z(s)}{H^{N_0}}.
	\label{eq:vector-profile-bounds}
\end{equation}
By \eqref{eq:vector-orders}, we have $N+N_1\leq N_0$, so \eqref{eq:vector-profile-bounds} and frequency localization imply
\begin{equation}
	\norm{P_kWf(s)}{L^2}\lesssim_{N} 2^{-Nk}\norm{z(s)}{H^{N_0}},\qquad k\geq0.
	\label{eq:uniform-high-frequency-tail}
\end{equation}

\section{Preliminaries}
\label{sec:linear-sources}

In this section, we collect several estimates that will be used below.
For a symbol $\fm$, set $\|\fm\|_{\mathcal S^\infty}:=\|\mathcal F^{-1}_{\xi,\eta}\fm\|_{L^1(\RR^6)}$.

\subsection{Nonstationary phase}
\label{subsec:nonstationary-phase}

\begin{lemma}
	\label{lem:scalar-nonstationary-phase}
	Let $N\geq1$ be an integer, $\Lambda,\epsilon>0$, $g\in C_c^N(\RR^3)$, and $\phi\in C^{N+1}(\RR^3;\RR)$. Suppose that, on a neighborhood of $\operatorname{supp}g$,
	\[
	|\nabla\phi|\geq1,\qquad |\partial^\alpha\phi|\leq C_\alpha\epsilon^{1-|\alpha|}, \qquad 2\leq|\alpha|\leq N+1.
	\]
	Then
	\[
	\left|\int_{\RR^3}e^{i\Lambda\phi(\zeta)}g(\zeta)\dd\zeta\right| \leq C(\Lambda\epsilon)^{-N} \sum_{|\alpha|\leq N}\epsilon^{|\alpha|} \|\partial^\alpha g\|_{L^1},
	\]
	where $C$ depends only on $N$ and the constants $C_\alpha$ for $2\leq|\alpha|\leq N+1$.
\end{lemma}

\begin{proof}
	On a neighborhood of $\operatorname{supp}g$, we have
	\[
	\frac{\nabla\phi}{|\nabla\phi|^2}\cdot\nabla e^{i\Lambda\phi}=i\Lambda e^{i\Lambda\phi},\qquad \left|\partial^\beta\left(\frac{\nabla\phi}{|\nabla\phi|^2}\right)\right|\lesssim_\beta\epsilon^{-|\beta|},\quad |\beta|\leq N,
	\]
	where the inequality follows from the chain rule. Integrating by parts $N$ times, we obtain the desired estimate.
\end{proof}

\subsection{Bilinear estimates}
\label{subsec:basic-bilinear-bounds}

For a symbol $\fm(\xi,\eta)$ and $F_1,F_2\in\mathcal S(\RR^3)$, define
\[
\mathcal F\{\mathcal B[F_1,F_2]\}(\xi) :=\int_{\RR^3}\fm(\xi,\eta) \widehat F_1(\xi-\eta)\widehat F_2(\eta)\dd\eta.
\]

For the following bilinear estimate, see \cite[Lemma~3.3]{IonescuLie2018} and \cite[Proposition~2.6(1)]{Deng2018}.

\begin{lemma}
	\label{lem:bilinear-kernel}
	Let $\fm\in\mathcal S^\infty$ and $1\leq p,q,r\leq\infty$ with $1/p+1/q=1/r$. Then
	\begin{equation}
		\bigl\|\mathcal B[F_1,F_2]\bigr\|_{L^r} \lesssim\norm{\fm}{\mathcal S^\infty} \norm{F_1}{L^p}\norm{F_2}{L^q}.
		\label{eq:bilinear-kernel-bound}
	\end{equation}
\end{lemma}

For the following estimate, see~\cite[Lemma~3.4(ii)]{You2026a}.

\begin{lemma}
	\label{lem:bilinear-L2}
	Let $\fm(\xi,\eta)$ be a measurable symbol. Suppose $F_i$ have Fourier supports $\abs\zeta\approx2^{k_i}$, and $\fm$ is bounded and supported where $\abs\xi\approx2^k$, $\abs{\xi-\eta}\approx2^{k_1}$, and $\abs\eta\approx2^{k_2}$.  Then
	\begin{equation}
		\norm{\mathcal B[F_1,F_2]}{L^2} \lesssim 2^{\frac32\min(k,k_1,k_2)} \norm{\fm}{L^\infty} \norm{F_1}{L^2}\norm{F_2}{L^2}.
		\label{eq:fourier-volume}
	\end{equation}
\end{lemma}

We will also use the following consequence of \eqref{eq:bilinear-kernel-bound} and Bernstein's inequality, as in \cite[Lemma~3.5]{You2026a}.

\begin{lemma}
	\label{lem:bilinear-output-bernstein}
	Let $\fm\in\mathcal S^\infty$ be supported where $|\xi|\approx2^k$. For $t'\in\RR$, $\mu,\nu=\pm$, $F,G\in L^2$, and $2\leq p,q\leq\infty$ with $1/p+1/q\geq1/2$, we have
	\begin{equation}
		\left\|\int_{\RR^3}e^{it'\Phi_{\mu\nu}}\fm(\xi,\eta) \widehat F(\xi-\eta)\widehat G(\eta)\dd\eta\right\|_{L^2_\xi} \lesssim 2^{3k(1/p+1/q-1/2)}\|\fm\|_{\mathcal S^\infty} \|e^{-i\mu t'H}F\|_{L^p}\|e^{-i\nu t'H}G\|_{L^q}.
		\label{eq:bilinear-output-bernstein}
	\end{equation}
\end{lemma}

\begin{proof}
	By Plancherel and the unitarity of $e^{it'H}$, it suffices to estimate $\|\mathcal B[e^{-i\mu t'H}F,e^{-i\nu t'H}G]\|_{L^2}$. We apply Bernstein's inequality on $|\xi|\approx2^k$ and then \eqref{eq:bilinear-kernel-bound} with $1/r=1/p+1/q$.
\end{proof}

To apply \eqref{eq:bilinear-output-bernstein} with a modulation cutoff $\chi\in\mathcal S(\RR)$, we follow the proof of~\cite[Lemma~7.4]{DengIonescuPausaderPusateri2017} and use Fourier inversion to write
\begin{equation}
	\chi(2^{-l}\Phi_{\mu\nu})e^{is\Phi_{\mu\nu}}=\int_{\RR}\widehat\chi(\rho)e^{i(s+2^{-l}\rho)\Phi_{\mu\nu}}\dd\rho.
	\label{eq:scalar-modulation-average-identity}
\end{equation}

\subsection{Linear estimates}
\label{subsec:linear-decay}

For the profile estimates in this subsection, fix $f\in L^2(\RR^3)$ and assume
\begin{equation}
	\norm f{Z_1}\leq1.
	\label{eq:bootstrap}
\end{equation}
By \eqref{eq:Z-norm} and \eqref{eq:bootstrap-assumption}, we have $\|Wf^\pm(s)\|_{Z_1}\leq\varepsilon_1$ for $|W|\leq N_1$ and $0\leq s\leq T$. By homogeneity, the linear estimates under \eqref{eq:bootstrap} apply to $Wf^\pm(s)$ with an additional factor of $\varepsilon_1$ on the right-hand side.

For $(k,j)\in\mathcal J$ and $0\leq n\leq j+1$, write
\begin{equation}
	f_{j,k,n}:=A_n^{(j)}f_{j,k} =P_{[k-2,k+2]}A_n^{(j)}Q_{jk}f, \qquad f_{j,k}=\sum_{n=0}^{j+1}f_{j,k,n}.
	\label{eq:reprojected-distance-atom}
\end{equation}

Define the fixed finite set of frequency indices
\[
\mathcal K_{\mathrm O} :=\{k:\operatorname{supp}\varphi_{[k-4,k+4]} \cap\operatorname{supp}A_{\geq1}\neq\varnothing\}.
\]
For every $k\in\mathcal K_{\mathrm O}$, the medium-frequency cutoff in \eqref{eq:fixed-low-high-split} is identically one on $\operatorname{supp}\varphi_{[k-4,k+4]}$.

\begin{lemma}
	\label{lem:atomic-bounds}
	Assume \eqref{eq:bootstrap}. For $(k,j)\in\mathcal J$ and $0\leq n\leq j+1$, we have
	\begin{equation}
		\|f_{j,k,n}\|_{L^2} \lesssim 2^{-2k_++(1/2-2\delta)k_-}2^{-(1+\delta)j+2\delta n}.
		\label{eq:distance-atom-L2}
	\end{equation}
	For $k\in\mathcal K_{\mathrm O}$, $2\leq p\leq\infty$, and $t'\in\RR$, we have
	\begin{equation}
		\|e^{-i t'H}f_{j,k,n}\|_{L^p} \lesssim_p 2^{-2k_+}2^{-(1+\delta)j} 2^{-(1/2-1/p-2\delta)n}.
		\label{eq:distance-atom-Lp}
	\end{equation}
	The dyadic $L^2$ bound is
	\begin{equation}
		\|P_kf\|_{L^2}\lesssim \mathfrak{a}_{k}, \qquad \mathfrak{a}_{k}=2^{(3/2-\delta)k_-}2^{-2k_+}.
		\label{eq:dyadic-L2}
	\end{equation}
	For every integer $q\geq0$, we have
	\begin{equation}
		\begin{split}
			&\|Q_{jk}f\|_{L^2} +2^{-qj}\left(\|\nabla_\xi^q\widehat{Q_{jk}f}\|_{L^2} +\|\nabla_\xi^q\widehat f_{j,k}\|_{L^2}\right) \lesssim_{q}2^{-2k_++(1/2-2\delta)k_-}
			\begin{cases}
				2^{-(1+\delta)j},&k\notin\mathcal K_{\mathrm O},\\
				2^{-(1-\delta)j},&k\in\mathcal K_{\mathrm O}.
			\end{cases}
		\end{split}
		\label{eq:atom-moments}
	\end{equation}
	After applying $A_{\leq0}$, the stronger bound holds for every $k\in\mathbb Z$ and integer $q\geq0$:
	\begin{equation}
		\|\nabla_\xi^q\widehat{A_{\leq0}f_{j,k}}\|_{L^2} \lesssim_{q}2^{-2k_++(1/2-2\delta)k_-}2^{qj-(1+\delta)j}.
		\label{eq:FG-atom-moments}
	\end{equation}
	For a smooth cutoff $\chi$ supported in a fixed compact annulus disjoint from $\operatorname{supp}A_{\geq1}$, put $g=\chi(D)f_{j,k}$. For every integer $q\geq0$, we have
	\begin{equation}
		\|g\|_{L^2}+2^{-qj}\|\nabla_\xi^q\widehat g\|_{L^2}\lesssim_{q,\chi}2^{-(1+\delta)j}.
		\label{eq:localized-inputs}
	\end{equation}
	For every $(k,j)\in\mathcal J$, we also have
	\begin{equation}
		\|\widehat f_{j,k}\|_{L^{3/2}} \lesssim 2^{-2k_++(1/2-2\delta)k_-}2^{k/2}2^{-(1+\delta)j}.
		\label{eq:atom-fourier-three-halves}
	\end{equation}
\end{lemma}

\begin{proof}
	We follow the proof of \cite[Lemma~3.6]{You2026a}, replacing the frequency factor $2^{(1/2-\delta)k_-}$ by $2^{(1/2-2\delta)k_-}$. For $k<0$ and $k\notin\mathcal K_{\mathrm O}$, the dyadic $L^2$ sum becomes
	\[
	\sum_{j\geq-k}2^{(1/2-2\delta)k-(1+\delta)j}\lesssim2^{(3/2-\delta)k}.
	\]
	For $k\in\mathcal K_{\mathrm O}$, both low-frequency weights are comparable to one, and the Fourier support of $f_{j,k,n}$ has volume $O(2^{-n})$. The estimates for the spatial cutoffs are unchanged. For \eqref{eq:localized-inputs}, we write $g=\chi(D)A_{\leq0}f_{j,k}$ and apply \eqref{eq:FG-atom-moments} and the product rule.
\end{proof}

\begin{lemma}
	\label{lem:distance-weighted-localization}
	For $(k,j)\in\mathcal J$, suppose $\bigl(\bigl|\abs\xi-\sqrt2\bigr|+2^{-j}\bigr)^{2\delta}h(\xi)\in L^2_\xi$.  Then
	\begin{equation}
		\sup_{0\leq n\leq j+1}2^{-2\delta n} \norm{A_n^{(j)}Q_{jk}\mathcal F^{-1}h}{L^2} \lesssim\norm{\bigl(\bigl|\abs\xi-\sqrt2\bigr|+2^{-j}\bigr)^{2\delta}h(\xi)}{L^2_\xi}.
		\label{eq:weighted-convolution}
	\end{equation}
	Let $D\geq0$ and suppose that $h\in L^2_\xi$ is supported in $\bigl||\xi|-\sqrt2\bigr|\leq D$. Then
	\begin{equation}
		\norm{Q_{jk}\mathcal F^{-1}h}{B_j}\lesssim 2^{(1+\delta)j}(D+2^{-j})^{2\delta}\norm{h}{L^2_\xi}.
		\label{eq:shell-output-L2}
	\end{equation}
\end{lemma}

\begin{proof}
	The proof of \cite[Lemma~3.7]{You2026a} applies with $2^{3/4}$ replaced by $\sqrt2$, since the distance to either sphere is $1$-Lipschitz.
\end{proof}

The next lemma follows from \cite[Theorem~1(a),(b)]{GuoPengWang2008} and interpolation with the $L^2$ bound.

\begin{lemma}
	\label{lem:dyadic-dispersive-estimates}
	Let $k\in\mathbb Z$ and $t\in\RR$.  For any $g$, the linear flow satisfies
	\begin{equation}
		\|e^{-i tH}P_kg\|_{L^\infty} \lesssim 2^{3k}\left(1+\abs t\frac{2^{4k}}{1+2^{2k}}\right)^{-3/2} \|P_kg\|_{L^1}.
		\label{eq:dyadic-L1-Linfty}
	\end{equation}
	Moreover, for $2\leq p\leq\infty$, we have
	\begin{equation}
		\|e^{-i tH}P_kg\|_{L^p} \lesssim_p 2^{(3-6/p)k} \left(1+\abs t\frac{2^{4k}}{1+2^{2k}}\right)^{-3/2+3/p} \|P_kg\|_{L^{p'}}.
		\label{eq:dyadic-Lp}
	\end{equation}
\end{lemma}

We set $z(t)=e^{-itH}f$. To isolate the term with the weaker spatial weight, we use $A_{\geq1}z=A_{\geq1}z^{\mathrm{med}}$ and write
\[
z=z^{\mathrm{lo}}+A_{\geq1}z^{\mathrm{med}} +A_{\leq0}z^{\mathrm{med}}+z^{\mathrm{hi}}.
\]

\begin{proposition}[Linear decay estimates]
	\label{prop:linear-decay}
	Let $f\in L^2(\RR^3)$ satisfy \eqref{eq:bootstrap}. For $t\geq0$, the linear flow $z(t)=e^{-i tH}f$ satisfies the following bounds.
	
	\textup{(i)} Let $2\leq p\leq6$ and set $a_p:=3/2-3/p$. Then, for every $k\in\mathbb Z$, we have
	\begin{equation}
		\sum_{j}\|e^{-i tH}f_{j,k}\|_{L^p} \lesssim_{p}
		\begin{cases}
			2^{(3-3/p-\delta)k}(1+t2^{4k})^{-a_p}, &k\leq0,\ k\notin\mathcal K_{\mathrm O},\\
			2^{(1-6/p)k}(1+t2^{2k})^{-a_p}, &k>0,\ k\notin\mathcal K_{\mathrm O},\\
			\langle t\rangle^{-a_p},&k\in\mathcal K_{\mathrm O},\quad 2\leq p<6/(1+2\delta),\\
			\langle t\rangle^{-a_p+\delta(3-12/p)},&k\in\mathcal K_{\mathrm O},\quad 6/(1+2\delta)\leq p\leq6.
		\end{cases}
		\label{eq:profile-Lp}
	\end{equation}
	The $L^\infty$ estimate is
	\begin{equation}
		\sum_{j}\|e^{-i tH}f_{j,k}\|_{L^\infty} \lesssim
		\begin{cases}
			2^{(3-\delta)k}(1+t2^{4k})^{-1-\delta},&k\leq0,\\[1mm]
			\min\{2^{-k/2},\, 2^{(1/2+\delta)k}(1+t2^{2k})^{-1-\delta}\},&k>0.
		\end{cases}
		\label{eq:dyadic-Linfty}
	\end{equation}
	
	\textup{(ii)} For $t\geq0$ and $2\leq p\leq6$, we have
	\begin{equation}
		\begin{aligned}
			&\sum_{(k,j)\in\mathcal J}\|e^{-itH}(f_{j,k})^{\mathrm{lo}}\|_{L^p} \lesssim_p \langle t\rangle^{-\min\{a_p,\,(3-3/p-\delta)/4\}}\bigl(1+\mathbf1_{\{p=9/(3+\delta)\}}\log\langle t\rangle\bigr),\\
			&\sum_{(k,j)\in\mathcal J}\|A_{\geq1}e^{-itH}(f_{j,k})^{\mathrm{med}}\|_{L^p} \lesssim_p \langle t\rangle^{-a_p+\delta(3-12/p)_+},\\
			&\sum_{(k,j)\in\mathcal J}\Bigl[\|A_{\leq0}e^{-itH}(f_{j,k})^{\mathrm{med}}\|_{L^p} +\|e^{-itH}(f_{j,k})^{\mathrm{hi}}\|_{L^p}\Bigr]\lesssim_p \langle t\rangle^{-a_p}.
		\end{aligned}
		\label{eq:sector-decay}
	\end{equation}
	The $L^\infty$ bounds are
	\begin{equation}
		\begin{aligned}
			&\sum_{(k,j)\in\mathcal J}\|e^{-itH}(f_{j,k})^{\mathrm{lo}}\|_{L^\infty} \lesssim \langle t\rangle^{-3/4+\delta/4},\\
			&\sum_{(k,j)\in\mathcal J}\Bigl[\|e^{-itH}(f_{j,k})^{\mathrm{med}}\|_{L^\infty} +\|e^{-itH}(f_{j,k})^{\mathrm{hi}}\|_{L^\infty}\Bigr]\lesssim \langle t\rangle^{-1-\delta}.
		\end{aligned}
		\label{eq:sector-decay-Linfty}
	\end{equation}
	
	\textup{(iii)} For every $t\geq0$, we also have
	\[
	\sum_k 2^{k_-}\|P_kz(t)\|_{L^\infty}\lesssim\langle t\rangle^{-1+\delta/4}, \qquad \sum_k 2^{2k_-}\|P_kz(t)\|_{L^\infty}\lesssim\langle t\rangle^{-1-\delta}.
	\]
\end{proposition}

\begin{proof}
	We first prove \textup{(i)} for $k\notin\mathcal K_{\mathrm O}$. Write $z_{j,k}(t)=e^{-itH}f_{j,k}$. Since $Q_{jk}f$ is supported in $|x|\lesssim2^j$ and $P_{[k-2,k+2]}$ is bounded on $L^1$, we have $\|f_{j,k}\|_{L^1}\lesssim2^{3j/2}\|Q_{jk}f\|_{L^2}$. By Bernstein's inequality, \eqref{eq:atom-moments}, and Lemma~\ref{lem:dyadic-dispersive-estimates}, we get
	\begin{equation}
		\|z_{j,k}(t)\|_{L^\infty} \lesssim 2^{-2k_++(1/2-2\delta)k_-} \min\left\{2^{3k/2-(1+\delta)j},\, 2^{3k}\left(1+t\frac{2^{4k}}{1+2^{2k}}\right)^{-3/2} 2^{(1/2-\delta)j}\right\}.
		\label{eq:atom-Linfty}
	\end{equation}
	For the time-dependent bounds in \eqref{eq:dyadic-Linfty}, we sum \eqref{eq:atom-Linfty} in $j$, splitting at $2^j\approx2^{-k}(1+t2^{4k}/(1+2^{2k}))$. For $k>0$, summing the first bound alone gives $2^{-k/2}$.
	
	For $2\leq p\leq6$, interpolating \eqref{eq:atom-moments} with the dispersive bound in \eqref{eq:atom-Linfty}, we obtain
	\begin{equation*}
		\|z_{j,k}(t)\|_{L^p} \lesssim_{p}2^{-2k_++(1/2-2\delta)k_-}2^{(3-6/p)k} \left(1+t\frac{2^{4k}}{1+2^{2k}}\right)^{-a_p}2^{-(3/p-1/2+\delta)j}.
	\end{equation*}
	Since $3/p-1/2+\delta\geq\delta$, summing over $j$ yields
	\[
	\sum_{j}\|z_{j,k}(t)\|_{L^p} \lesssim_{p}\left(1+t\frac{2^{4k}}{1+2^{2k}}\right)^{-a_p}
	\begin{cases}
		2^{(3-3/p-\delta)k},&k\leq0,\\
		2^{(1-6/p)k},&k>0.
	\end{cases}
	\]
	This proves \eqref{eq:profile-Lp} for $k\notin\mathcal K_{\mathrm O}$.
	
	To finish \textup{(i)}, suppose $k\in\mathcal K_{\mathrm O}$. Since $2^k\approx1$, the low-frequency weight in Lemma~\ref{lem:atomic-bounds} is comparable to one. Replacing $2^{3/4}$ by $\sqrt2$ preserves the bounds on the widths of the shells and the derivatives of the cutoffs $A_n^{(j)}$. We therefore obtain \eqref{eq:profile-Lp} and \eqref{eq:dyadic-Linfty}, as in the proof of \cite[Proposition~3.9]{You2026a}. For \eqref{eq:dyadic-Linfty}, we sum first in $j$ for each $n$, and then in $n$.
	
	We now sum in $k$ to prove \textup{(ii)} and \textup{(iii)}. For $k\leq0$, we have $1+t2^{4k}\geq\langle t\rangle 2^{4k}$. We split the sum at $2^k\approx\langle t\rangle^{-1/4}$. By \eqref{eq:profile-Lp}, for $2\leq p\leq6$, the first sum in \eqref{eq:sector-decay} is bounded by
	\[
	C_p\sum_{2^k\leq\langle t\rangle^{-1/4}}2^{(3-3/p-\delta)k} +C_p\langle t\rangle^{-a_p} \sum_{\langle t\rangle^{-1/4}<2^k\leq1}2^{(9/p-3-\delta)k}.
	\]
	Summing in $k$ proves the first bound in \eqref{eq:sector-decay}, with a logarithmic loss at $p=9/(3+\delta)$. For $p=\infty$, we use \eqref{eq:dyadic-Linfty} to obtain
	\[
	\sum_{k\leq0}\sum_j\|z_{j,k}(t)\|_{L^\infty} \lesssim\sum_{2^k\leq\langle t\rangle^{-1/4}}2^{(3-\delta)k} +\langle t\rangle^{-1-\delta}\sum_{\langle t\rangle^{-1/4}<2^k\leq1}2^{-(1+5\delta)k} \lesssim\langle t\rangle^{-3/4+\delta/4}.
	\]
	This implies the first bound in \eqref{eq:sector-decay-Linfty}.
	
	Since $A_{\geq1}$ has an $L^1$ kernel and $A_{\geq1}f_{j,k}=0$ for $k\notin\mathcal K_{\mathrm O}$, the second bound in \eqref{eq:sector-decay} follows from \eqref{eq:profile-Lp} for $k\in\mathcal K_{\mathrm O}$. At medium frequencies, \eqref{eq:FG-atom-moments} and H\"older's inequality with weight $\langle 2^{-j}x\rangle^2$ imply $\|A_{\leq0}f_{j,k}\|_{L^{p'}}\lesssim_p 2^{-(3/p-1/2+\delta)j}$. Applying \eqref{eq:dyadic-Lp} and summing in $k,j$, we obtain
	\[
	\sum_{(k,j)\in\mathcal J}\|A_{\leq0}e^{-itH}(f_{j,k})^{\mathrm{med}}\|_{L^p} \lesssim_p \langle t\rangle^{-a_p}\sum_{j\geq0}2^{-(3/p-1/2+\delta)j} \lesssim_p \langle t\rangle^{-a_p}.
	\]
	The $L^\infty$ estimate for these frequencies follows by summing \eqref{eq:dyadic-Linfty}.
	
	For $k>0$ and $0\leq t\leq1$, Bernstein's inequality and \eqref{eq:atom-moments} imply
	\[
	\sum_j\|z_{j,k}(t)\|_{L^p}\lesssim_p 2^{-(1/2+3/p)k},\qquad 2\leq p\leq\infty.
	\]
	Only $k>0$ with $k\notin\mathcal K_{\mathrm O}$ contribute to $z^{\mathrm{hi}}$. For $t\geq1$, \eqref{eq:profile-Lp} and \eqref{eq:dyadic-Linfty} imply
	\[
	\sum_j\|z_{j,k}(t)\|_{L^p}\lesssim_p 2^{-2k}t^{-a_p}\quad(2\leq p\leq6),\qquad \sum_j\|z_{j,k}(t)\|_{L^\infty}\lesssim 2^{-(3/2+\delta)k}t^{-1-\delta}.
	\]
	The $L^\infty$ bound holds for all $k>0$. Summing in $k$ completes the proof of \textup{(ii)}.
	
	The preceding bounds for $k>0$ also suffice for \textup{(iii)}. For $k\leq0$, we use \eqref{eq:dyadic-Linfty} to obtain
	\begin{align*}
		\sum_{k\leq0}2^k\|P_kz(t)\|_{L^\infty} &\lesssim\sum_{2^k\leq\langle t\rangle^{-1/4}}2^{(4-\delta)k} +\langle t\rangle^{-1-\delta}\sum_{\langle t\rangle^{-1/4}<2^k\leq1}2^{-5\delta k} \lesssim\langle t\rangle^{-1+\delta/4},\\
		\sum_{k\leq0}2^{2k}\|P_kz(t)\|_{L^\infty} &\lesssim\langle t\rangle^{-1-\delta}\sum_{k\leq0}2^{(1-5\delta)k} \lesssim\langle t\rangle^{-1-\delta}.
	\end{align*}
	This completes the proof of Proposition~\ref{prop:linear-decay}.
\end{proof}

We collect some consequences of Lemma~\ref{lem:atomic-bounds} and Proposition~\ref{prop:linear-decay}.

\begin{corollary}
	\label{cor:summed-atom-bounds}
	Assume \eqref{eq:bootstrap}.
	
	\textup{(i)} For $t'\in\RR$ and $(k,j)\in\mathcal J$, we have
	\begin{equation}
		\|e^{-i t'H}f_{j,k}\|_{L^{24/11}} \lesssim 2^{k/8-2k_+}2^{-(1+\delta)j}.
		\label{eq:large-J-strong-Lp}
	\end{equation}
	We also have
	\begin{equation}
		\sum_j\|f_{j,k}\|_{L^2}\lesssim\mathfrak a_k,\qquad k\in\mathbb Z.
		\label{eq:summed-atom-bounds}
	\end{equation}
	
	\textup{(ii)} Let $m\geq0$ and $|t'|\approx2^m$. For $k\in\mathbb Z$, we have
	\begin{equation}
		\sum_{j}\|e^{-i t'H}f_{j,k}\|_{L^{24}} \lesssim 2^{-3k/2}2^{-(1+\delta/2)m}.
		\label{eq:large-J-summed-L24}
	\end{equation}
	Moreover,
	\begin{equation}
		\begin{aligned}
			\sum_j\|e^{-it'H}f_{j,k}\|_{L^4} &\lesssim 2^{-3m/4-(3/4+\delta)k_- -2k_+},\\
			\sum_j\|e^{-it'H}f_{j,k}\|_{L^6} &\lesssim 2^{-(1-\delta)m-(3/2+\delta)k_- -2k_+}.
		\end{aligned}
		\label{eq:dyadic-L4-L6}
	\end{equation}
	Summing over both indices, we have
	\begin{equation}
		\begin{aligned}
			\sum_{(k,j)\in\mathcal J}\|e^{-it'H}f_{j,k}\|_{L^4}&\lesssim2^{-(9/16-\delta/4)m},\\
			\sum_{(k,j)\in\mathcal J}\|e^{-it'H}f_{j,k}\|_{L^\infty}&\lesssim2^{-(3/4-\delta/4)m}.
		\end{aligned}
		\label{eq:summed-atom-decay}
	\end{equation}
	All the estimates hold for $f^\pm$.
\end{corollary}

\begin{proof}
	Summing \eqref{eq:atom-moments} over $j$ proves \eqref{eq:summed-atom-bounds}.
	
	For \eqref{eq:large-J-strong-Lp} with $k\notin\mathcal K_{\mathrm O}$, we use Bernstein and \eqref{eq:atom-moments}. For $k\in\mathcal K_{\mathrm O}$, we sum \eqref{eq:distance-atom-Lp} with $p=24/11$, using $1/24-2\delta>0$ and $2^k\approx1$.
	
	For \eqref{eq:dyadic-L4-L6}, take $p=4,6$ in \eqref{eq:profile-Lp} and use $(1+2^{m+4k})^{-a_p}\leq 2^{-a_p(m+4k)}$ for $k\leq0$. For $k\in\mathcal K_{\mathrm O}$, the $L^6$ estimate has the loss $2^{\delta m}$. Summing the bounds in \eqref{eq:sector-decay} and \eqref{eq:sector-decay-Linfty} at time $|t'|$ proves \eqref{eq:summed-atom-decay}.
	
	To prove \eqref{eq:large-J-summed-L24}, we interpolate between $L^6$ and $L^\infty$ for each atom and sum in $j$ by H\"older's inequality. For $k\notin\mathcal K_{\mathrm O}$, \eqref{eq:dyadic-L4-L6} and \eqref{eq:dyadic-Linfty} bound the sum by
	\[
	C2^{-(1+\delta/2)m}2^{-(9/8+4\delta)k_--(13/8+3\delta/4)k_+} \lesssim 2^{-(1+\delta/2)m}2^{-3k/2}.
	\]
	The same bound holds for $k\in\mathcal K_{\mathrm O}$ since $2^k\approx1$. Conjugation preserves the estimates.
\end{proof}

\section{Energy estimates}
\label{sec:energy}

We use a quadratic normal-form correction where $|\xi-\eta|\,|\eta|$ is small. In the remaining quadratic terms, $H(\xi)^{-1}\lesssim_{k_{\mathrm{lo}}}2^{2k}$ for $|\eta|\approx2^k$ and $k\leq k_{\mathrm{lo}}$. This allows us to apply Proposition~\ref{prop:linear-decay}\textup{(iii)}.

\begin{proposition}[Uniform energy estimate]
	\label{prop:energy}
	Let $z$ be a smooth solution of \eqref{eq:equation} on $[0,T]$ with $z(0)=z_0$. Assume $\norm{z_0}{H^{N_0}}\leq\varepsilon_0$ and the bootstrap bound \eqref{eq:bootstrap-assumption}.  Then
	\begin{equation}
		\sup_{0\leq s\leq T}\norm{z(s)}{H^{N_0}} \lesssim_{N}\varepsilon_0+\varepsilon_1^2.
		\label{eq:energy-bound}
	\end{equation}
\end{proposition}

\begin{proof}
	By Lemma~\ref{lem:phase-gap}, we have $|\Phi_{\mu\nu}|\geq 1/2$ on the support of $\varphi(2^{-k_{\mathrm{lo}}-5}|\xi-\eta|\,|\eta|)$, since $k_{\mathrm{lo}}+10<0$. Define $\mathcal B_{\mu\nu}$ by the symbol
	\[
	b_{\mu\nu}(\xi,\eta) =\frac{c_{\mu\nu}}{H(\xi)\Phi_{\mu\nu}(\xi,\eta)} \varphi\!\left(2^{-k_{\mathrm{lo}}-5}|\xi-\eta|\,|\eta|\right).
	\]
	Set $w=z+\sum_{\mu,\nu=\pm} \mathcal B_{\mu\nu}(z^\mu,z^\nu)$ and $\mathcal N_\mu=(i\partial_t-\mu H)z^\mu$. Then
	\[
	(i\partial_t-H)w =\sum_{\mu,\nu=\pm} \bigl(\mathcal Q_{\mu\nu}[z^\mu,z^\nu] +\mathcal B_{\mu\nu}(\mathcal N_\mu,z^\nu) +\mathcal B_{\mu\nu}(z^\mu,\mathcal N_\nu)\bigr),
	\]
	where $\mathcal Q_{\mu\nu}$ is defined by
	\[
	\mathcal F\{\mathcal Q_{\mu\nu}[g,h]\}(\xi) :=\frac{c_{\mu\nu}}{H(\xi)} \int_{\RR^3}\left[1-\varphi\!\left(2^{-k_{\mathrm{lo}}-5}|\xi-\eta|\,|\eta|\right)\right] \widehat g(\xi-\eta)\widehat h(\eta)\dd\eta.
	\]
	
	The cutoff in $b_{\mu\nu}$ excludes the region where both input frequencies exceed $1$. Thus
	\[
	b_{\mu\nu}(\xi,\eta) =b_{\mu\nu}(\xi,\eta) \varphi_{\leq0}(\xi-\eta)\varphi_{\leq0}(\eta) +\sum_{k\geq1}b_{\mu\nu}(\xi,\eta) \bigl[\varphi_k(\xi-\eta)+\varphi_k(\eta)\bigr].
	\]
	The first symbol has bounded $\mathcal S^\infty$-norm. By symmetry, it remains to estimate the $\mathcal S^\infty$-norm of $b_{\mu\nu}(\xi,\eta)\varphi_k(\xi-\eta)$ for $k\geq1$.
	
	Set $\xi=2^ku+2^{-k}v$, $\eta=2^{-k}v$, and define
	\[
	\widetilde b_k(u,v) :=b_{\mu\nu}(2^ku+2^{-k}v,2^{-k}v)\varphi_0(u).
	\]
	Its support satisfies $1/2\leq|u|\leq2$ and $|v|\leq2^{k_{\mathrm{lo}}+7}$. In these variables,
	\[
	\begin{aligned}
		\Phi_{+\nu}(\xi,\eta) &=2^{-k}\int_0^1\nabla H(2^ku+\theta2^{-k}v)\cdot v\dd\theta -\nu H(2^{-k}v),\\
		\Phi_{-\nu}(\xi,\eta) &=H(2^ku+2^{-k}v)+H(2^ku)-\nu H(2^{-k}v) \approx2^{2k}.
	\end{aligned}
	\]
	These identities and $|\Phi_{\mu\nu}|\geq1/2$ imply, for any multi-indices $\alpha,\alpha'$,
	\[
	\|\partial_u^\alpha\partial_v^{\alpha'}\widetilde b_k\|_{L^\infty} \lesssim_{\alpha,\alpha',k_{\mathrm{lo}}}2^{-2k}.
	\]
	By the above change of variables and integration by parts in $u$ and $v$, we obtain
	\[
	\|\mathcal F^{-1}_{\xi,\eta} [b_{\mu\nu}(\xi,\eta)\varphi_k(\xi-\eta)]\|_{L^1(\RR^6)} =\|\mathcal F^{-1}_{u,v}\widetilde b_k\|_{L^1(\RR^6)} \lesssim_{k_{\mathrm{lo}}}2^{-2k}.
	\]
	Summing these kernel bounds, we obtain
	\[
	\|\mathcal F^{-1}_{\xi,\eta}b_{\mu\nu}\|_{L^1(\RR^6)} \lesssim_{k_{\mathrm{lo}}}1+\sum_{k\geq1}2^{-2k} \lesssim_{k_{\mathrm{lo}}}1.
	\]
	For arbitrary $g,h$, Lemma~\ref{lem:bilinear-kernel} implies
	\[
	\bigl\|\mathcal B_{\mu\nu}(g,h)\bigr\|_{L^2} \lesssim\min\{\norm g{L^2}\norm h{L^\infty}, \, \norm g{L^\infty}\norm h{L^2}\}.
	\]
	
	Fix $k_2\in\mathbb Z$. To estimate $H\mathcal Q_{\mu\nu}[g,P_{k_2}h]$, we write the symbol of $H\mathcal Q_{\mu\nu}$ as
	\[
	c_{\mu\nu}-c_{\mu\nu}\varphi\bigl(2^{-k_{\mathrm{lo}}-5}|\xi-\eta|\,|\eta|\bigr).
	\]
	We estimate the first term by H\"older's inequality. For the second term, we insert $\varphi_{[k_2-4,k_2+4]}(\eta)$ and rescale $\xi-\eta=2^{-k_2}u$, $\eta=2^{k_2}v$. The resulting symbol
	\[
	-c_{\mu\nu}\varphi\bigl(2^{-k_{\mathrm{lo}}-5}|u|\,|v|\bigr)\varphi_{[-4,4]}(v)
	\]
	is smooth, compactly supported, and independent of $k_2$. Hence its $\mathcal S^\infty$-norm is uniformly bounded, and Lemma~\ref{lem:bilinear-kernel} implies
	\[
	\bigl\|H\mathcal Q_{\mu\nu}[g,P_{k_2}h]\bigr\|_{L^2} \lesssim_{k_{\mathrm{lo}}}\norm g{L^2}\norm{P_{k_2}h}{L^\infty}.
	\]
	
	For $k_2\leq k_{\mathrm{lo}}$, the cutoffs imply
	\[
	|\eta|\leq2^{k_2+1},\qquad |\xi-\eta|\geq2^{k_{\mathrm{lo}}-k_2+4}\geq16.
	\]
	Hence $|\xi|\gtrsim_{k_{\mathrm{lo}}}2^{-k_2}$, so $H(\xi)^{-1}\lesssim_{k_{\mathrm{lo}}}2^{2k_2}$. By Plancherel and the preceding bound, we obtain
	\[
	\bigl\|\mathcal Q_{\mu\nu}[g,P_{k_2}h]\bigr\|_{L^2} \lesssim_{k_{\mathrm{lo}}}\norm g{L^2}\norm{P_{k_2}h}{L^\infty}
	\begin{cases}
		1,&k_2>k_{\mathrm{lo}},\\
		2^{2k_2},&k_2\leq k_{\mathrm{lo}},
	\end{cases}
	\]
	using $H(\xi)^{-1}\leq1$ for $k_2>k_{\mathrm{lo}}$.
	
	We apply the Leibniz rule to $\mathcal B_{\mu\nu}$ and $\mathcal Q_{\mu\nu}$ and use the preceding estimates with $g=W_1z^\mu(t)$ and $h=W_2z^\nu(t)$, where $|W_1|+|W_2|\leq N_0$. By symmetry, we may assume $|W_2|\leq|W_1|$, so that $|W_2|\leq N_1$. For $\mathcal B_{\mu\nu}$, by \eqref{eq:vector-profile-bounds} and \eqref{eq:sector-decay-Linfty}, we obtain
	\begin{equation}
		\norm{w(t)-z(t)}{H^{N_0}} \lesssim\varepsilon_1\langle t\rangle^{-3/4+\delta/4}\norm{z(t)}{H^{N_0}} \lesssim\varepsilon_1^2\langle t\rangle^{-3/4+\delta/4}.
		\label{eq:energy-correction-bound}
	\end{equation}
	In particular, $\norm{w(0)}{H^{N_0}}\leq\varepsilon_0+C_{N_0}\varepsilon_1^2$.
	
	For $\mathcal Q_{\mu\nu}$, we further decompose the second input as $h=\sum_{k_2}P_{k_2}h$. Summing over $k_2$, the signs, and the terms in the Leibniz expansion, we obtain
	\begin{equation}
		\sum_{\mu,\nu=\pm}\bigl\| \mathcal Q_{\mu\nu}[z^\mu(t),z^\nu(t)]\bigr\|_{H^{N_0}} \lesssim A(t)\norm{z(t)}{H^{N_0}},
		\label{eq:quadratic-energy}
	\end{equation}
	where
	\begin{equation}
		A(t):=\sum_{|\alpha|\leq N_1} \left[\sum_{k_2>k_{\mathrm{lo}}}\norm{P_{k_2}\partial^\alpha z(t)}{L^\infty} +\sum_{k_2\leq k_{\mathrm{lo}}}2^{2k_2}\norm{P_{k_2}\partial^\alpha z(t)}{L^\infty}\right] \lesssim\varepsilon_1\langle t\rangle^{-1-\delta}.
		\label{eq:energy-coefficient}
	\end{equation}
	Since $1\lesssim_{k_{\mathrm{lo}}}2^{2(k_2)_-}$ for $k_2>k_{\mathrm{lo}}$, \eqref{eq:energy-coefficient} follows from \eqref{eq:vector-profile-bounds} and Proposition~\ref{prop:linear-decay}\textup{(iii)} applied to $\partial^\alpha f(t)$.
	
	For the cubic terms, we use \eqref{eq:equation}, the Leibniz rule, and the $L^2\times L^\infty$ and $L^\infty\times L^2$ bounds for $\mathcal B_{\mu\nu}$. Since $H(\xi)^{-1}\in H^2_\xi(\RR^3)$, its inverse Fourier transform belongs to $L^1$, so $H^{-1}$ is bounded on $L^\infty$. We put the factor with the most derivatives in $L^2$, and the other two in $L^\infty$. By \eqref{eq:sector-decay-Linfty}, we obtain
	\begin{equation}
		\sum_{\mu,\nu=\pm}\Bigl[ \bigl\|\mathcal B_{\mu\nu}(\mathcal N_\mu(t),z^\nu(t))\bigr\|_{H^{N_0}} +\bigl\|\mathcal B_{\mu\nu}(z^\mu(t),\mathcal N_\nu(t))\bigr\|_{H^{N_0}}\Bigr] \lesssim\varepsilon_1^2\langle t\rangle^{-3/2+\delta/2}\norm{z(t)}{H^{N_0}}.
		\label{eq:cubic-energy}
	\end{equation}
	
	Duhamel's formula for $w$ in $H^{N_0}$ and \eqref{eq:quadratic-energy}--\eqref{eq:cubic-energy} imply
	\[
	\begin{aligned}
		\norm{w(t)}{H^{N_0}} &\leq\norm{w(0)}{H^{N_0}} +C_{N_0}\int_0^t \bigl[\varepsilon_1\langle s\rangle^{-1-\delta} +\varepsilon_1^2\langle s\rangle^{-3/2+\delta/2}\bigr]\norm{z(s)}{H^{N_0}}\dd s\\
		&\leq\varepsilon_0+C_{N_0}\varepsilon_1^2.
	\end{aligned}
	\]
	Combining this estimate with \eqref{eq:energy-correction-bound}, we obtain \eqref{eq:energy-bound}.
\end{proof}

\section{The nonlinear profile estimate}
\label{sec:nonlinear-setup}

We now turn to the $Z$-norm estimate in Proposition~\ref{prop:bootstrap}.

\subsection{Time localization and bilinear operators}
\label{subsec:time-slabs}

Let $T>0$. Let $z$ be a smooth solution on $[0,T]$, satisfying \eqref{eq:bootstrap-assumption}, and fix $t\in[0,T]$.  For $t<4$, take $q_0=\mathbf1_{[0,t]}$ and $q_m=0$ for $m\geq1$.

For $t\geq4$, let $L=\lfloor\log_2t\rfloor$ and choose functions $q_0,\ldots,q_{L+1}:\RR\to[0,1]$ such that
\begin{equation}
	\begin{gathered}
		\sum_{m=0}^{L+1}q_m(s)=\mathbf1_{[0,t]}(s),\qquad \operatorname{supp}q_0\subset[0,2],\qquad \operatorname{supp}q_{L+1}\subset[t-2,t],\\
		\operatorname{supp}q_m\subset[2^{m-1},2^{m+1}] \quad(1\leq m\leq L),\qquad \int_0^t|q_m'(s)|\dd s\lesssim1 \quad(0\leq m\leq L+1).
	\end{gathered}
	\label{eq:time-cutoffs}
\end{equation}
Here $q_1,\ldots,q_L\in C_c^\infty(\RR)$, while $q_0,q_{L+1}$ are smooth on $[0,t]$; $q_m'$ denotes the derivative on $(0,t)$, extended by zero. Set $q_m=0$ for $m\geq L+2$. For every nonzero $q_m$ with $m\geq1$, we have $q_m(0)=0$, $\operatorname{supp}q_m\subset[2^{m-2},2^{m+1}]$, and
\[
\norm{q_m}{L^1}\lesssim2^m,\qquad \int_0^t|q_m'(s)|\dd s+|q_m(t)|\lesssim1.
\]
For $t\geq4$, only $q_{L+1}$ is nonzero at $s=t$, with $q_{L+1}(t)=1$. These bounds are uniform in $t$ and the choice of cutoffs satisfying \eqref{eq:time-cutoffs}. Set $I_m:=\operatorname{supp}q_m\cap[0,t]$.

Write $f_k^\mu=P_kf^\mu$.  For time-dependent inputs $F,G$, define the time-localized bilinear operators
\[
\begin{aligned}
	\mathcal F\{\mathcal T^{\mu\nu}_m[F,G]\}(\xi) &:=\frac{1}{H(\xi)}\int_0^t q_m(s)\int_{\RR^3} e^{i s\Phi_{\mu\nu}(\xi,\eta)} \widehat F(s,\xi-\eta)\widehat G(s,\eta)\dd\eta\dd s,\\
	\mathcal T^{\mu\nu}_{m;k}[F,G] &:=\varphi_{[k-4,k+4]}(D)\mathcal T^{\mu\nu}_m[F,G].
\end{aligned}
\]
For $(k,j)\in\mathcal J$, we have $Q_{jk}\mathcal T^{\mu\nu}_{m;k}=Q_{jk}\mathcal T^{\mu\nu}_m$.

\phantomsection
\label{par:output-multiplier}
For $k,k_1,k_2\in\mathbb Z$, we have
\[
\mathcal F\{P_k\mathcal T_m^{\mu\nu} [f_{k_1}^\mu,f_{k_2}^\nu]\}(\xi) =\int_0^t q_m(s)\int_{\RR^3} e^{is\Phi_{\mu\nu}(\xi,\eta)}\fm(\xi,\eta) \widehat f_{k_1}^\mu(s,\xi-\eta) \widehat f_{k_2}^\nu(s,\eta)\dd\eta\dd s,
\]
where
\[
\fm(\xi,\eta) =\frac{\varphi_k(\xi)}{H(\xi)} \varphi_{[k_1-4,k_1+4]}(\xi-\eta) \varphi_{[k_2-4,k_2+4]}(\eta).
\]
We may insert the input cutoffs, since $P_{[k-4,k+4]}f_{j,k}=f_{j,k}$ for every $(k,j)\in\mathcal J$. By rescaling and Young's inequality, we obtain
\begin{equation}
	\norm{\mathcal F^{-1}_{\xi,\eta}\fm}{L^1(\RR^6)} +\norm{\fm}{L^\infty} \lesssim2^{-2k_+}.
	\label{eq:output-multiplier-bound}
\end{equation}

\subsection{The main reduction}
\label{subsec:main-reduction}

The estimates below and in Sections~\ref{sec:common-estimates}--\ref{sec:resonant-estimates} are uniform in $t$ and in the choice of the time partition. For fixed $q_m$, we may also replace the upper limit $t$ by any $u\in[0,t]$, since $|q_m(0)|+\int_0^u|q_m'(s)|\dd s+|q_m(u)|\lesssim1$.

For the solutions in Proposition~\ref{prop:bootstrap}, we have $\partial_t f\in C([0,T];H^{N_0})$ by \eqref{eq:profile-equation} and the algebra property of $H^{N_0}$. By Duhamel's formula,
\[
f(t)-f(0) =-i\sum_{\mu,\nu}c_{\mu\nu} \sum_{m\geq0}\mathcal T_m^{\mu\nu}[f^\mu,f^\nu].
\]

By the Leibniz rule and \eqref{eq:Z-norm}, the nonlinear profile estimate in Proposition~\ref{prop:bootstrap} reduces to the following $Z_1$ estimate.

\begin{proposition}[Nonlinear profile estimate]
	\label{prop:nonlinear-profile}
	Assume \eqref{eq:bootstrap-assumption}.  Let $t\in[0,T]$, with the cutoffs $q_m$ as in Section~\ref{subsec:time-slabs}. Fix $\mu,\nu=\pm$ and $W_1,W_2$ with $|W_1|+|W_2|\leq N_1$. For every integer $m\geq0$, we have
	\begin{equation}
		\bigl\|\mathcal T_m^{\mu\nu}[W_1f^\mu,W_2f^\nu]\bigr\|_{Z_1} \lesssim_{N} \varepsilon_1^2 2^{-\gamma m}.
		\label{eq:nonlinear-Z1-target}
	\end{equation}
\end{proposition}

By dyadic frequency decomposition and \eqref{eq:distance-Z}, \eqref{eq:nonlinear-Z1-target} follows from the stronger estimate below.

\begin{proposition}[Dyadic bilinear estimate]
	\label{prop:nonlinear-slab}
	Assume \eqref{eq:bootstrap-assumption}. Let $t\in[0,T]$, with the cutoffs $q_m$ as in Section~\ref{subsec:time-slabs}. Fix $\mu,\nu=\pm$ and $W_1,W_2$ with $|W_1|+|W_2|\leq N_1$. For every integer $m\geq0$ and $(k,j)\in\mathcal J$, we have
	\begin{equation}
		\sum_{k_1,k_2}2^{2k_+-(1/2-2\delta)k_-}\bigl\|Q_{jk} \mathcal T^{\mu\nu}_{m;k} [P_{k_1}W_1f^\mu,P_{k_2}W_2f^\nu]\bigr\|_{B_j} \lesssim\varepsilon_1^2 2^{-\gamma m}.
		\label{eq:nonlinear-target}
	\end{equation}
\end{proposition}

We prove Proposition~\ref{prop:nonlinear-slab} in Sections~\ref{sec:common-estimates}--\ref{sec:resonant-estimates}.

\subsection{\texorpdfstring{Bounds for $\partial_s f$}{Bounds for the profile time derivative}}
\label{sec:source-estimates}

When integrating by parts in time, we use the following bounds for $W\partial_s f^\pm$.

\begin{lemma}
	\label{lem:profile-derivative}
	Assume \eqref{eq:bootstrap-assumption} and let $|W|\leq N_1$. For $m\geq0$, $s\in I_m$, and $k\in\mathbb Z$, we have
	\begin{equation}
		\|P_k W\partial_s f^\pm(s)\|_{L^2} \lesssim \varepsilon_1^2 2^{-2k_+} \min\left\{2^{-(9/8-\delta/2)m},\, 2^{-(21/16-\delta/4)m-(3/4+\delta)k_-}\right\}.
		\label{eq:profile-derivative}
	\end{equation}
\end{lemma}

\begin{proof}
	By conjugation, it suffices to estimate $W\partial_s f^+$. By \eqref{eq:profile-equation} and unitarity,
	\[
	\|P_k W\partial_s f^+(s)\|_{L^2} \lesssim 2^{-2k_+} \sum_{\mu,\nu=\pm}\|P_kW(z^\mu z^\nu)(s)\|_{L^2}.
	\]
	Since $\langle s\rangle\approx2^m$ for $s\in I_m$, \eqref{eq:vector-profile-bounds} and \eqref{eq:sector-decay} with $p=4$ imply, for $|W|\leq N_1$,
	\[
	\sum_{k'\in\mathbb Z}\|P_{k'}Wz^\pm(s)\|_{L^4} \lesssim\varepsilon_1 2^{-(9/16-\delta/4)m}.
	\]
	By the product rule and H\"older's inequality, $\|W(z^\mu z^\nu)(s)\|_{L^2}\lesssim\varepsilon_1^2 2^{-(9/8-\delta/2)m}$. This proves the first bound in \eqref{eq:profile-derivative}.
	
	It remains to prove the second bound in \eqref{eq:profile-derivative}. Since $k_-\leq0$, we may assume $m\geq1$, so that $s\approx2^m$. Since at least one input has frequency $\gtrsim2^k$, we use \eqref{eq:dyadic-L4-L6} on this input to obtain
	\[
	\sum_{k'\geq k-10}\|P_{k'}Wz^\pm(s)\|_{L^4} \lesssim \varepsilon_1 2^{-3m/4} \sum_{k'\geq k-10}2^{-(3/4+\delta)(k')_--2(k')_+} \lesssim \varepsilon_1 2^{-3m/4-(3/4+\delta)k_-}.
	\]
	Using the first $L^4$ estimate on the other input proves \eqref{eq:profile-derivative}.
\end{proof}

\section{Frequency and spatial reductions}
\label{sec:common-estimates}

This section reduces Proposition~\ref{prop:nonlinear-slab} to Proposition~\ref{prop:reduced-slab}, stated at its end.
Fix $\mu,\nu$ and $W_1,W_2$ as in Proposition~\ref{prop:nonlinear-slab}. We may assume $\varepsilon_1>0$. For $i=1,2$, set
\[
\ff_i^\pm:=\varepsilon_1^{-1}W_i f^\pm,\qquad \ff_{i,k}^\pm:=P_k\ff_i^\pm,\qquad \ff_{i,j,k}^\pm:=P_{[k-2,k+2]}Q_{jk}\ff_i^\pm.
\]
We omit the signs when they are fixed by the phase. All estimates are uniform in $W_1,W_2$.

By \eqref{eq:bootstrap-assumption}, \eqref{eq:vector-profile-bounds}, and \eqref{eq:dyadic-L2}, for $0\leq s\leq T$ and $i=1,2$, we have
\[
\|\ff_i^\pm(s)\|_{Z_1}+\|\ff_i^\pm(s)\|_{H^{N_0-N_1}}\lesssim1,\qquad \|P_k\ff_i^\pm(s)\|_{L^2}\lesssim\mathfrak a_k.
\]
For $s\in I_m$, we use \eqref{eq:profile-derivative} in the form
\[
\|P_k\partial_s\ff_i^\pm(s)\|_{L^2} \lesssim \varepsilon_1 2^{-2k_+} \min\left\{2^{-(9/8-\delta/2)m},\, 2^{-(21/16-\delta/4)m-(3/4+\delta)k_-}\right\}.
\]

\begin{lemma}
	\label{lem:frequency-sieve}
	Let $k,k_1,k_2\in\mathbb Z$. With $\mathfrak{a}_k$ as in \eqref{eq:dyadic-L2}, we have
	\begin{equation}
		2^{-(1/2-2\delta)k_-}2^{3\min(k,k_1,k_2)/2} \mathfrak{a}_{k_1}\mathfrak{a}_{k_2} \lesssim 2^{-2(\max(k_1,k_2))_++5(\min(k_1,k_2))_-/2}.
		\label{eq:frequency-factor}
	\end{equation}
	For $k_1\leq k_2$, $m\geq0$, and $(k,j)\in\mathcal J$, with $N$ as in \eqref{eq:output-parameters}, we have
	\begin{equation}
		2^{2k_+-(1/2-2\delta)k_-}\big\|Q_{jk}\mathcal T^{\mu\nu}_{m;k}[\ff_{1,k_1}^\mu,\ff_{2,k_2}^\nu]\big\|_{B_j} \lesssim_N 2^{m+(1+\delta)j+5(k_1)_-/2-(k_1)_+/2-N(k_2)_+}.
		\label{eq:unified-slab-bound}
	\end{equation}
\end{lemma}

\begin{proof}
	By symmetry, we may assume $k_1\leq k_2$ in \eqref{eq:frequency-factor}. By \eqref{eq:dyadic-L2},
	\[
	2^{-(1/2-2\delta)k_-+3\min(k,k_1,k_2)/2}\mathfrak a_{k_1} \leq 2^{(1+2\delta)(k_1)_-+3(k_1)_+/2}\mathfrak a_{k_1} \leq 2^{5(k_1)_-/2-(k_1)_+/2}.
	\]
	Multiplying by $\mathfrak a_{k_2}\leq2^{-2(k_2)_+}$ proves \eqref{eq:frequency-factor}.
	
	For \eqref{eq:unified-slab-bound}, we use \eqref{eq:uniform-high-frequency-tail} on the second input if $k_2>0$ and \eqref{eq:dyadic-L2} otherwise. By \eqref{eq:fourier-volume} and \eqref{eq:time-cutoffs},
	\begin{equation}
		\big\|Q_{jk}\mathcal T^{\mu\nu}_{m;k}[\ff_{1,k_1}^\mu,\ff_{2,k_2}^\nu]\big\|_{L^2} \lesssim_N 2^{m-2k_++3\min(k,k_1,k_2)/2}\mathfrak a_{k_1}2^{-N(k_2)_+}.
		\label{eq:crude-bilinear}
	\end{equation}
	We now apply \eqref{eq:strong-output-bound} and absorb $2^{-(1/2-2\delta)k_-}$ into the frequency factor as above. This proves \eqref{eq:unified-slab-bound}.
\end{proof}

\begin{proposition}[Elementary frequency reductions]
	\label{prop:elementary-frequency-reductions}
	Let $m\geq0$ and $(k,j)\in\mathcal J$.
	
	\textup{(i)} We have
	\begin{equation}
		\sum_{\min(k_1,k_2)\leq-(m+j)/2} 2^{2k_+-(1/2-2\delta)k_-}\bigl\|Q_{jk}\mathcal T^{\mu\nu}_{m;k} [\ff_{1,k_1}^\mu,\ff_{2,k_2}^\nu]\bigr\|_{B_j} \lesssim 2^{-\gamma m}.
		\label{eq:elementary-input-bound}
	\end{equation}
	
	\textup{(ii)} We have
	\begin{equation}
		\sum_{\max(k_1,k_2)\geq\delta^2(m+j)/3} 2^{2k_+-(1/2-2\delta)k_-}\bigl\|Q_{jk}\mathcal T^{\mu\nu}_{m;k} [\ff_{1,k_1}^\mu,\ff_{2,k_2}^\nu]\bigr\|_{B_j} \lesssim2^{-\gamma(m+j)}.
		\label{eq:high-input-reduction}
	\end{equation}
	
\end{proposition}

\begin{proof}
	Exchanging the inputs if necessary, we may assume $k_1\leq k_2$. For (i), we sum \eqref{eq:unified-slab-bound} first over $k_2\geq k_1$. Since $\sum_{k_2\geq k_1}2^{-N(k_2)_+}\lesssim 1+|k_1|$, the left-hand side of \eqref{eq:elementary-input-bound} is bounded by
	\[
	C_N2^{m+(1+\delta)j}\sum_{k_1\leq-(m+j)/2}(1+|k_1|)2^{5k_1/2} \lesssim_N (1+m+j)2^{-m/4-(1/4-\delta)j}\lesssim 2^{-\gamma m}.
	\]
	For (ii), we sum first in $k_1$, using $\sum_{k_1}2^{5(k_1)_-/2-(k_1)_+/2}\lesssim1$. Since $N\delta^2/3=4/3$, the left-hand side of \eqref{eq:high-input-reduction} is bounded by
	\[
	C_N2^{m+(1+\delta)j}\sum_{k_2\geq\delta^2(m+j)/3}2^{-Nk_2} \lesssim_N 2^{-m/3-(1/3-\delta)j}\lesssim 2^{-\gamma(m+j)}.
	\]
\end{proof}

Define the input-frequency set
\begin{equation}
	\mathcal I_{m,j} :=\left\{(k_1,k_2)\in\mathbb Z^2: -\frac12(m+j)<\min(k_1,k_2)\leq\max(k_1,k_2) <\frac{\delta^2}{3}(m+j)\right\}.
	\label{eq:balanced-input-set}
\end{equation}

For every $m\geq0$, Proposition~\ref{prop:elementary-frequency-reductions} reduces the sum over $k_1,k_2$ in \eqref{eq:nonlinear-target} to pairs in $\mathcal I_{m,j}$.

\begin{proposition}[Approximate finite speed of propagation]
	\label{prop:approx-finite-speed}
	Let $m\geq0$ and $(k,j)\in\mathcal J$. Then
	\begin{equation}
		\sum_{k_1,k_2} 2^{2k_+-(1/2-2\delta)k_-} \bigl\|Q_{jk}\mathcal T^{\mu\nu}_{m;k}[\ff_{1,k_1}^\mu,\ff_{2,k_2}^\nu]\bigr\|_{B_j} \lesssim 2^{-\gamma m},
		\label{eq:approx-finite-speed-bound}
	\end{equation}
	where the sum is over all $(k_1,k_2)\in\mathbb Z^2$ satisfying
	\[
	j\geq m+\frac{3}{2}(\max(k_1,k_2))_-+(\max(k_1,k_2))_++C_2.
	\]
\end{proposition}

\begin{proof}
	By Proposition~\ref{prop:elementary-frequency-reductions}, it suffices to consider $(k_1,k_2)\in\mathcal I_{m,j}$ in \eqref{eq:approx-finite-speed-bound}. For each such pair, set
	\begin{equation}
		v=v_{k,k_1,k_2} :=2^{3k_-+k_+}+2^{3(k_1)_-+(k_1)_+} +2^{3(k_2)_-+(k_2)_+}.
		\label{eq:propagation-velocity}
	\end{equation}
	By \eqref{eq:dyadic-support-relations}, $-j\leq k\leq\max(k_1,k_2)+10$. Combining this with the lower bound on $j$ in the proposition, we find $m\leq5j/2+C$. Moreover, by \eqref{eq:propagation-velocity},
	\[
	v\lesssim 2^{3(\max(k_1,k_2))_-+(\max(k_1,k_2))_+}.
	\]
	Taking $C_2$ sufficiently large, we obtain
	\begin{equation}
		m\leq \frac{5}{2}j +C,\qquad (\max(k_1,k_2))_+\leq j,\qquad 2^mv\leq2^{j-C_2/2}.
		\label{eq:approx-finite-speed-transport}
	\end{equation}
	We may assume that $j$ is large, since otherwise $m$ is bounded and \eqref{eq:unified-slab-bound} suffices. We estimate each pair $(k_1,k_2)$ separately. By \eqref{eq:balanced-input-set} and \eqref{eq:approx-finite-speed-transport}, there are $O((1+j)^2)$ pairs.
	
	\emph{Case 1. $-k\geq(1-\vartheta_0)j$.} The support of the spatial cutoff may contain the origin. In this case, by \eqref{eq:balanced-input-set} and \eqref{eq:approx-finite-speed-transport},
	\[
	|\xi|\max\{|\eta|,|\xi-\eta|\} \lesssim 2^{k+\max(k_1,k_2)} \leq 2^{-(1-\vartheta_0)j+\delta^2(m+j)/3}\lesssim2^{-j/2}.
	\]
	Thus $|\Phi_{\mu\nu}|\geq1/2$ by Lemma~\ref{lem:phase-gap}. Integrating by parts in $s$, we apply \eqref{eq:fourier-volume} with the symbol $\fm/\Phi_{\mu\nu}$ and use the first bound in \eqref{eq:profile-derivative} when $\partial_s$ falls on either input. By \eqref{eq:strong-output-bound} and the bounds on $q_m$ in Section~\ref{subsec:time-slabs}, the contribution of each frequency pair to \eqref{eq:approx-finite-speed-bound} is at most
	\[
	C2^{(1+\delta)j+(1+2\delta)k} \bigl(1+\varepsilon_1 2^{-(1/8-\delta/2)m}\bigr) \lesssim 2^{-[\delta-(1+2\delta)\vartheta_0]j}.
	\]
	
	We now assume $-k<(1-\vartheta_0)j$. In particular, $|x|\approx2^j$ on the support of $\widetilde\varphi_j^{(k)}$. We write $\ff_{i,k_i}=\sum_{j_i}\ff_{i,j_i,k_i}$ for $i=1,2$.
	
	\emph{Case 2. $\min(j_1,j_2)\leq(1-\vartheta_0)j$.} We integrate by parts in $\xi$. By exchanging the inputs if necessary, assume $j_1\leq j_2$. With $\fm$ as in Section~\ref{subsec:time-slabs}, we have
	\[
	\begin{aligned}
		&Q_{jk}\mathcal T^{\mu\nu}_{m;k} [\ff_{1,j_1,k_1}^\mu,\ff_{2,j_2,k_2}^\nu](x)\\
		&\quad=\widetilde\varphi_j^{(k)}(x)\int_0^t q_m(s) \iint_{\RR^3\times\RR^3}e^{i(x\cdot\xi+s\Phi_{\mu\nu}(\xi,\eta))}\fm(\xi,\eta) \hat\ff_{1,j_1,k_1}^\mu(s,\xi-\eta) \hat\ff_{2,j_2,k_2}^\nu(s,\eta)\dd\xi\dd\eta\dd s.
	\end{aligned}
	\]
	Put $A_i:=\sup_{s\in I_m}\|Q_{j_i k_i}\ff_i^{\sigma}(s)\|_{L^2}$ for $(i,\sigma)=(1,\mu),(2,\nu)$. Let $\epsilon=2^{-\max(-k,j_1)}$, $s\in I_m$, and $x\in\operatorname{supp}\widetilde\varphi_j^{(k)}$. For $\Psi=x\cdot\xi+s\Phi_{\mu\nu}$, \eqref{eq:velocity-hessian-sizes}, \eqref{eq:xi-phase-gradient}, and \eqref{eq:approx-finite-speed-transport} give
	\[
	s\abs{\nabla_\xi\Phi}\lesssim2^mv\ll2^j, \qquad \abs{\nabla_\xi\Psi}\geq |x|/2\approx2^j, \qquad (2^j\epsilon)^{-1}\leq2^{-\vartheta_0 j}.
	\]
	
	By \eqref{eq:reprojected-atom-bounds}, we have $\|\nabla_\zeta^q\hat\ff_{1,j_1,k_1}^\mu(s)\|_{L^2}\lesssim_q\epsilon^{-q}A_1$ for $0\leq q\leq N_\xi$, while $\|\ff_{2,j_2,k_2}^\nu(s)\|_{L^2}\lesssim A_2$. The phase and symbol satisfy, for $0\leq r\leq N_\xi$,
	\begin{align}
		|\nabla_\xi^{r+1}\Phi_{\mu\nu}| &\lesssim_r v\epsilon^{-r},
		\label{eq:propagation-phase-derivatives}\\
		|\nabla_\xi^r\fm(\xi,\eta)| &\lesssim_r2^{-2k_+}\epsilon^{-r},
		\label{eq:propagation-symbol-derivatives}\\
		|\nabla_\xi^{r+1}\Psi| &\lesssim_r2^j\epsilon^{-r}.
		\label{eq:propagation-local-phase}
	\end{align}
	Indeed, rescaling \eqref{eq:group-velocity}, we get
	\[
	|\nabla^{r+1}H(\zeta)|\lesssim_r|\zeta|^{-r}|\nabla H(\zeta)|,\qquad \zeta\neq0.
	\]
	Since $j_1\geq-k_1$, we have $2^{-k}+2^{-k_1}\lesssim\epsilon^{-1}$. Thus \eqref{eq:propagation-phase-derivatives} follows from \eqref{eq:xi-phase-gradient}, and \eqref{eq:propagation-local-phase} follows from $sv\ll2^j$. For \eqref{eq:propagation-symbol-derivatives}, each $\xi$-derivative on $\varphi_k(\xi)/H(\xi)$ costs at most $C2^{-k}$, and each one on the cutoff in $\xi-\eta$ costs at most $C2^{-k_1}$.
	
	At fixed $s,x,\eta$, we take $\Lambda=|x|/2$ and $\phi=\Psi/\Lambda$ in Lemma~\ref{lem:scalar-nonstationary-phase}. Then $|\nabla_\xi\phi|\geq1$, and \eqref{eq:propagation-local-phase} implies $|\nabla_\xi^{r+1}\phi|\lesssim_r\epsilon^{-r}$ for $1\leq r\leq N_\xi$. We gain $(2^j\epsilon)^{-N_\xi}$ and apply Cauchy--Schwarz on the frequency supports. Since $\max(k_1,k_2)\leq j$ and $N_\xi\vartheta_0=10$ by \eqref{eq:output-parameters}, we have
	\[
	(2^j\epsilon)^{-N_\xi} 2^{\frac32(j+\max(k_1,k_2))} \leq 2^{-10j+3j}\leq 2^{-5j}.
	\]
	Integrating against $q_m$, we obtain
	\begin{equation}
		\|Q_{jk}\mathcal T^{\mu\nu}_{m;k}[\ff_{1,j_1,k_1}^\mu,\ff_{2,j_2,k_2}^\nu]\|_{L^2} \lesssim2^m2^{-2k_+}2^{\frac32\min(k,k_1,k_2)}2^{-5j}A_1A_2.
		\label{eq:propagation-operator-bound}
	\end{equation}
	
	We sum \eqref{eq:propagation-operator-bound} in $j_1,j_2$ using \eqref{eq:atom-moments}, which implies $\sum_{j_i}A_i\lesssim\mathfrak a_{k_i}$. By \eqref{eq:strong-output-bound}, \eqref{eq:frequency-factor}, and \eqref{eq:approx-finite-speed-transport}, the contribution for each frequency pair is bounded by
	\[
	C2^{m+(1+\delta)j-5j}2^{-2(\max(k_1,k_2))_++5(\min(k_1,k_2))_-/2} \lesssim 2^{-j}.
	\]
	
	\emph{Case 3. $\min(j_1,j_2)>(1-\vartheta_0)j$.} We may assume $k_1\leq k_2$. For $s\in I_m$, by H\"older's and Young's inequalities and \eqref{eq:output-multiplier-bound}, we have
	\[
	\left\|\int_{\RR^3}e^{is\Phi_{\mu\nu}(\xi,\eta)}\fm(\xi,\eta) \widehat{\ff}_{1,j_1,k_1}^{\mu}(s,\xi-\eta) \widehat{\ff}_{2,j_2,k_2}^{\nu}(s,\eta)\dd\eta\right\|_{L^2_\xi} \lesssim 2^{k/2-2k_+} \|\widehat{\ff}_{1,j_1,k_1}^{\mu}(s)\|_{L^{3/2}} \|\widehat{\ff}_{2,j_2,k_2}^{\nu}(s)\|_{L^{3/2}}.
	\]
	Applying \eqref{eq:atom-fourier-three-halves} and including the output weight, we obtain
	\begin{equation}
		2^{k/2-(1/2-2\delta)k_-} \prod_{i=1}^2 2^{k_i/2-2(k_i)_++(1/2-2\delta)(k_i)_-} \lesssim 2^{(2-4\delta)(k_2)_-}.
		\label{eq:propagation-two-tail-fixed-time}
	\end{equation}
	Indeed, if $k_2<0$, each input contributes at most $2^{(1-2\delta)k_2}$, and $k\leq k_2+10$. If $k_2\geq0$, the factor $2^{k_+/2}$ is absorbed by $2^{-3k_2/2}$ up to a constant.
	
	We sum $2^{-(1+\delta)(j_1+j_2)}$ over $j_1,j_2>(1-\vartheta_0)j$ and integrate in time. By \eqref{eq:strong-output-bound} and \eqref{eq:propagation-two-tail-fixed-time}, the contribution for each pair is at most
	\[
	C2^{m-(1+\delta)(1-2\vartheta_0)j+(2-4\delta)(k_2)_-} \lesssim 2^{-[\delta-2(1+\delta)\vartheta_0]j}.
	\]
	Here we used $m\leq j-3(k_2)_-/2-(k_2)_+$ and $2-4\delta>3/2$.
	
	Summing over $(k_1,k_2)\in\mathcal I_{m,j}$ in Cases~1--3, we bound the remaining part of \eqref{eq:approx-finite-speed-bound} by
	\[
	C(1+j)^2\,2^{-[\delta-2(1+\delta)\vartheta_0]j} \lesssim 2^{-\delta j/2}\lesssim 2^{-\gamma m},
	\]
	where we used \eqref{eq:balanced-input-set}, \eqref{eq:approx-finite-speed-transport}, and $\vartheta_0=\delta^2$.
\end{proof}

Every remaining $(k_1,k_2)\in\mathcal I_{m,j}$ therefore satisfies
\begin{equation}
	j<m+\frac{3}{2}\bigl(\max(k_1,k_2)\bigr)_-+\bigl(\max(k_1,k_2)\bigr)_++C_2.
	\label{eq:output-reduction-box}
\end{equation}
For $k_1\leq k_2<0$, the bound $j<m+3k_2/2+C_2$ will allow us to absorb the factor $2^{-(5/4+\delta)k_2}$ in the cubic estimate in Proposition~\ref{prop:large-modulation}.

Combining \eqref{eq:balanced-input-set} and \eqref{eq:output-reduction-box}, we obtain
\[
\left(1-\frac{\delta^2}{3}\right)j <\left(1+\frac{\delta^2}{3}\right)m+C_2.
\]
For $m>M_0\geq2C_2$, this implies $m+j<3m$ and hence $(\max(k_1,k_2))_+<\delta^2m$. In this range, it remains to consider the pairs satisfying
\begin{equation}
	\begin{gathered}
		-\frac12(m+j)<\min(k_1,k_2)\leq \max(k_1,k_2) <\delta^2m,\\
		j\leq m+\frac{3}{2}\bigl(\max(k_1,k_2)\bigr)_-+\bigl(\max(k_1,k_2)\bigr)_++C_2\leq(1+\delta^2)m+C_2.
	\end{gathered}
	\label{eq:geometric-region}
\end{equation}

Since $M_0\geq2C_2$, \eqref{eq:geometric-region} and $\gamma=\delta^3$ imply
\begin{equation}
	m+j\leq(2+\delta^2)m+C_2\leq3m, \qquad 6\gamma<\frac{\delta}{10}<\frac1{64}.
	\label{eq:pair-decay}
\end{equation}
By \eqref{eq:geometric-region} and \eqref{eq:pair-decay}, the number of pairs satisfies
\begin{equation}
	\#\{(k_1,k_2):\eqref{eq:geometric-region}\} \lesssim(1+m)^2.
	\label{eq:outer-frequency-count}
\end{equation}

\begin{proposition}[Reduced bilinear estimate]
	\label{prop:reduced-slab}
	Let $m>M_0$ and $(k,j)\in\mathcal J$. Fix $(k_1,k_2)\in\mathbb Z^2$ satisfying \eqref{eq:geometric-region}. Then
	\begin{equation}
		2^{2k_+-(1/2-2\delta)k_-}\bigl\|Q_{jk}\mathcal T^{\mu\nu}_{m;k} [\ff_{1,k_1}^\mu,\ff_{2,k_2}^\nu]\bigr\|_{B_j} \lesssim 2^{-2\gamma(m+j)}.
		\label{eq:reduced-slab}
	\end{equation}
	
\end{proposition}

\begin{proof}[Reduction of Proposition~\ref{prop:nonlinear-slab} to Proposition~\ref{prop:reduced-slab}]
	
	For $0\leq m\leq M_0$, we first prove
	\begin{equation}
		\sum_{k_1,k_2}2^{2k_+-(1/2-2\delta)k_-} \bigl\|Q_{jk}\mathcal T^{\mu\nu}_{m;k}[\ff_{1,k_1}^\mu,\ff_{2,k_2}^\nu]\bigr\|_{B_j} \lesssim_{M_0}2^{-\gamma m}.
		\label{eq:bounded-slabs}
	\end{equation}
	By Propositions~\ref{prop:elementary-frequency-reductions} and~\ref{prop:approx-finite-speed}, it suffices to sum over $(k_1,k_2)\in\mathcal I_{m,j}$ satisfying \eqref{eq:output-reduction-box}. As above, $(1-\delta^2/3)j<(1+\delta^2/3)M_0+C_2$. Thus $j$ is bounded, and so are $k_1,k_2$ by \eqref{eq:balanced-input-set}. Summing \eqref{eq:unified-slab-bound} over these pairs proves \eqref{eq:bounded-slabs}.
	
	For $m>M_0$, Proposition~\ref{prop:reduced-slab} and \eqref{eq:outer-frequency-count} bound the contribution of $(k_1,k_2)$ satisfying \eqref{eq:geometric-region} to the sum in \eqref{eq:nonlinear-target} by
	\[
	C_{N_0,\delta}(1+m)^2 2^{-2\gamma(m+j)} \lesssim2^{-\gamma m}.
	\]
	For pairs outside $\mathcal I_{m,j}$, we apply Proposition~\ref{prop:elementary-frequency-reductions}. For pairs in $\mathcal I_{m,j}$ that fail \eqref{eq:output-reduction-box}, we apply Proposition~\ref{prop:approx-finite-speed}. Combining these estimates with \eqref{eq:bounded-slabs} and restoring the factor $\varepsilon_1^2$, we obtain \eqref{eq:nonlinear-target}.
\end{proof}

\section{Estimates at large modulation}
\label{sec:large-modulation}

In this section and Section~\ref{sec:resonant-estimates}, we fix $m>M_0$, $(k,j)\in\mathcal J$, and $(k_1,k_2)\in\mathbb Z^2$ satisfying \eqref{eq:geometric-region}. Integrating by parts in time, we obtain one quadratic normal-form term and two cubic terms.

\subsection{Modulation decomposition and the normal form}
\label{subsec:modulation-decomposition}

For $m>M_0$, set
\begin{equation}
	l_1:=\left\lfloor-\left(1-\frac\delta4\right)m\right\rfloor, \qquad l_0:=-C_2.
	\label{eq:lowest-phase-index}
\end{equation}
We refer to $l\geq l_0$ as large modulation and to $l_1\leq l<l_0$ as small modulation.  Since $m>M_0\geq2C_2$, we have $l_1<l_0$.

Using the cutoffs from Section~\ref{subsec:dyadic-localization}, define
\begin{equation}
	\varphi_l^{[l_1,\infty)}(r) :=
	\begin{cases}
		\varphi_l(r),&l>l_1,\\
		\displaystyle\varphi_{\leq l_1}(r) =\varphi(2^{-l_1}r),&l=l_1.
	\end{cases}
	\label{eq:truncated-phase-cutoffs}
\end{equation}
Throughout this subsection, we assume that $\widehat F$ and $\widehat G$ are supported in $|\zeta|\approx2^{k_1}$ and $|\zeta|\approx2^{k_2}$, respectively. For $l\geq l_1$, define
\[
\begin{split}
	\mathcal F\{\mathcal T^{\mu\nu}_{m,l;k}[F,G]\}(\xi) &:=\frac{\varphi_{[k-4,k+4]}(\xi)}{H(\xi)} \int_0^t q_m(s)\int e^{i s\Phi_{\mu\nu}(\xi,\eta)} \varphi_l^{[l_1,\infty)} \bigl(\Phi_{\mu\nu}(\xi,\eta)\bigr) \widehat F(s,\xi-\eta) \widehat G(s,\eta)\dd\eta\dd s.
\end{split}
\]
By \eqref{eq:truncated-phase-cutoffs}, we have
\[
\mathcal T^{\mu\nu}_{m;k}[F,G] =\sum_{l\geq l_1}\mathcal T^{\mu\nu}_{m,l;k}[F,G].
\]

Finally, since $\abs{\xi-\eta}\approx2^{k_1}$ and $\abs\eta\approx2^{k_2}$, we have $\abs{\Phi_{\mu\nu}(\xi,\eta)}\lesssim2^{2(\max(k_1,k_2))_+}$. Hence the modulation cutoff vanishes unless
\begin{equation}
	l\leq2(\max(k_1,k_2))_++C.
	\label{eq:phase-upper-support}
\end{equation}

At $l=l_1$, the phase may vanish, so we do not integrate by parts in time.  For $l>l_1$, integration by parts in $s$ introduces the factor $\abs{\Phi_{\mu\nu}}^{-1}\approx2^{-l}$. At large modulation, we have \mbox{$\sum_{l\geq l_0}2^{-l}=2^{C_2+1}\lesssim_{C_2}1$}.

For $l>l_1$ and $s\in\RR$, define
\begin{equation}
	\begin{split}
		\mathcal F\{\widetilde{\mathcal I}_{l,s}^{\mu\nu}[F,G]\}(\xi) :=\frac{\varphi_{[k-4,k+4]}(\xi)}{H(\xi)} \int e^{i s\Phi_{\mu\nu}(\xi,\eta)} \frac{\varphi_l(\Phi_{\mu\nu}(\xi,\eta))} {\Phi_{\mu\nu}(\xi,\eta)} \widehat F(\xi-\eta)\widehat G(\eta)\dd\eta.
	\end{split}
	\label{eq:average-normal-form-operator}
\end{equation}

For time-dependent $F,G$, we combine the boundary term and the term with $q_m'$ in
\begin{equation}
	\mathcal A^{\mu\nu}_{m,l;k}[F,G] :=\int_0^t q_m'(s)\widetilde{\mathcal I}_{l,s}^{\mu\nu}[F(s),G(s)]\dd s -q_m(t)\widetilde{\mathcal I}_{l,t}^{\mu\nu}[F(t),G(t)].
	\label{eq:normal-form-A}
\end{equation}
For the input pairs $(\partial_s F,G)$ and $(F,\partial_s G)$, we use the operator
\[
\mathcal B^{\mu\nu}_{m,l;k}[F,G] :=\int_0^t q_m(s)\widetilde{\mathcal I}_{l,s}^{\mu\nu}[F(s),G(s)]\dd s.
\]

For every $m>M_0$ with $q_m\not\equiv0$ and every $l>l_1$, integration by parts in $s$, using $q_m(0)=0$, gives
\begin{equation}
	\mathcal T^{\mu\nu}_{m,l;k}[\ff_{1,k_1}^\mu,\ff_{2,k_2}^\nu] =i\mathcal A^{\mu\nu}_{m,l;k}[\ff_{1,k_1}^\mu,\ff_{2,k_2}^\nu] +i\mathcal B^{\mu\nu}_{m,l;k}[\partial_s \ff_{1,k_1}^\mu,\ff_{2,k_2}^\nu] +i\mathcal B^{\mu\nu}_{m,l;k}[\ff_{1,k_1}^\mu,\partial_s \ff_{2,k_2}^\nu].
	\label{eq:normal-form-identity}
\end{equation}

Set $\psi_0(u):=\varphi_0(u)/u$, extended by zero near $u=0$. Applying $P_k$ to \eqref{eq:average-normal-form-operator} and using \eqref{eq:scalar-modulation-average-identity}, we obtain
\begin{equation}
	P_k\widetilde{\mathcal I}_{l,s}^{\mu\nu}[F,G] =2^{-l}\int_{\RR}\widehat\psi_0(\rho)e^{it'H}P_kH^{-1} \big[(e^{-i\mu t'H}F)(e^{-i\nu t'H}G)\big]\dd\rho, \qquad t'=s+2^{-l}\rho.
	\label{eq:normal-form-inversion}
\end{equation}
In \eqref{eq:normal-form-inversion}, only the exponential factors involve $t'$. We evaluate the profiles at $s$ in the time integrals and at $t$ in the boundary term. For $s\in I_m$ and $|\rho|\leq2^{m+l-3}$, we have $t'\in[2^{m-3},2^{m+2}]$. For $l\geq l_0$, we have $m+l\geq m-C_2\geq m/2$. The rapid decay of $\widehat\psi_0$ therefore implies, for every $M\geq1$,
\begin{equation}
	\sum_{l\geq l_0}2^{-l} \int_{|\rho|>2^{m+l-3}}|\widehat\psi_0(\rho)|\dd\rho {}\lesssim_{C_2,M}2^{-Mm}.
	\label{eq:large-modulation-rho-tail}
\end{equation}

\subsection{Estimate of the normal-form terms}
\label{subsec:normal-form}

\begin{proposition}
	\label{prop:large-modulation}
	The large-modulation contribution satisfies
	\[
	\sum_{l\geq l_0}2^{2k_+-(1/2-2\delta)k_-} \bigl\|Q_{jk}\mathcal T^{\mu\nu}_{m,l;k} [\ff_{1,k_1}^\mu,\ff_{2,k_2}^\nu]\bigr\|_{B_j} \lesssim2^{-2\gamma(m+j)}.
	\]
\end{proposition}

\begin{proof}
	We apply \eqref{eq:normal-form-inversion} to the three terms in \eqref{eq:normal-form-identity}. By \eqref{eq:strong-output-bound} and \eqref{eq:output-multiplier-bound}, the remaining weight is $2^{(1+\delta)j-(1/2-2\delta)k_-}\leq 2^{(3/2-\delta)j}$. By \eqref{eq:fourier-volume}, \eqref{eq:dyadic-L2}, \eqref{eq:profile-derivative}, \eqref{eq:large-modulation-rho-tail}, and $j\leq(1+\delta^2)m+C_2$, the contribution of $|\rho|>2^{m+l-3}$ is $O_\delta(2^{-10m})$ after integration in $s$ and summation in $l$.
	
	For $|\rho|\leq2^{m+l-3}$, we have $t'\approx2^m$. We apply Proposition~\ref{prop:linear-decay} and Corollary~\ref{cor:summed-atom-bounds} at time $t'$ to the input profiles.
	
	We first estimate the boundary term and the integral containing $q_m'$.
	We may assume $k_1\leq k_2$. By \eqref{eq:geometric-region},
	\begin{equation}
		j\leq m+\frac{3}{2}(k_2)_-+(k_2)_++C_2,\qquad k_2<\delta^2m.
		\label{eq:ordered-propagation}
	\end{equation}
	As in the proof of~\cite[Proposition~7.2]{You2026a}, we use Bernstein's inequality on the output. Here we take $(p,q)=(8/3,4)$ in \eqref{eq:bilinear-output-bernstein}. By \eqref{eq:profile-Lp} and \eqref{eq:dyadic-L4-L6}, we have
	\[
	\|e^{-i\mu t'H}\ff_{1,k_1}^\mu(s)\|_{L^{8/3}}\lesssim2^{-3m/8},\qquad \|e^{-i\nu t'H}\ff_{2,k_2}^\nu(s)\|_{L^4}\lesssim 2^{-3m/4-(3/4+\delta)(k_2)_--2(k_2)_+}.
	\]
	Indeed, for $k_1\leq0$ outside $\mathcal K_{\mathrm O}$, the first bound follows from
	\[
	2^{(15/8-\delta)k_1}(1+2^{m+4k_1})^{-3/8} \leq 2^{-3m/8+(3/8-\delta)k_1}\leq 2^{-3m/8}.
	\]
	The factor $2^{3k/8}$ from Bernstein's inequality absorbs part of the low-frequency weight. Since $-k_-\leq j$ and $k\leq k_2+10$, we have
	\[
	(1+\delta)j-(1/2-2\delta)k_-+3k/8 \leq(9/8-\delta)j+3(k_2)_+/8+C.
	\]
	We integrate in $\rho$ in \eqref{eq:normal-form-inversion} and sum over $l\geq l_0$. Using $|q_m(t)|+\|q_m'\|_{L^1}\lesssim1$ and $\sum_{l\geq l_0}2^{-l}\lesssim_{C_2}1$, we bound the contribution of the quadratic terms by
	\begin{align*}
		&C2^{(9/8-\delta)j-9m/8-(3/4+\delta)(k_2)_--13(k_2)_+/8}
		\lesssim_{C_2} 2^{-\delta m+(15/16-5\delta/2)(k_2)_--(1/2+\delta)(k_2)_+} \lesssim 2^{-\delta m},
	\end{align*}
	where we used \eqref{eq:ordered-propagation}.
	
	We next consider the two integrals containing a time derivative of an input.
	Suppose $\partial_s$ falls on the first input. Applying \eqref{eq:bilinear-output-bernstein} with $(p,q)=(2,6)$ and $(2,\infty)$ and using Bernstein's inequality on the second input in the latter case, we obtain, for either ordering of $k_1,k_2$,
	\begin{align*}
		&2^{2k_+}\big\|P_k H^{-1}\big[(e^{-i\mu t'H}\partial_s\ff_{1,k_1}^\mu(s)) (e^{-i\nu t'H}\ff_{2,k_2}^\nu(s))\big]\big\|_{L^2}
		\lesssim 2^{\min(k,k_2)/2} \|\partial_s\ff_{1,k_1}^\mu(s)\|_{L^2} \|e^{-i\nu t'H}\ff_{2,k_2}^\nu(s)\|_{L^6}.
	\end{align*}
	For the second input, we claim that
	\begin{equation}
		2^{k_2/2}\|e^{-i\nu t'H}\ff_{2,k_2}^\nu(s)\|_{L^6} \lesssim\min\left\{2^{-(3/4-\delta/4)m},\, 2^{-15m/16-(3/4+\delta)(k_2)_-}\right\}.
		\label{eq:weighted-input-L6}
	\end{equation}
	For $k_2\leq0$ and $k_2\notin\mathcal K_{\mathrm O}$, \eqref{eq:profile-Lp} bounds the left-hand side by $C2^{(3-\delta)k_2}(1+2^{m+4k_2})^{-1}$. The two bounds follow from
	\[
	(1+2^{m+4k_2})^{-1}\leq \min\left\{2^{-(3/4-\delta/4)(m+4k_2)},\,2^{-15(m+4k_2)/16}\right\}.
	\]
	For the remaining frequencies, the claim follows from \eqref{eq:dyadic-L4-L6} since $1-\delta>15/16$.
	
	After extracting the factor $2^{k_2/2}$ in \eqref{eq:weighted-input-L6}, we have
	\[
	2^{-(1/2-2\delta)k_-+(\min(k,k_2)-k_2)/2} \lesssim 2^{-(\max(k_1,k_2))_-/2}.
	\]
	Indeed, for $k\geq0$, the left-hand side is at most one. For $k<0$, we use $\min(k,k_2)-k_2=k-\max(k,k_2)$ and $k_1\leq\max(k,k_2)+10$.
	
	For $k_1\geq k_2$, we combine the second bound in \eqref{eq:profile-derivative} with the first in \eqref{eq:weighted-input-L6}. For $k_1<k_2$, we reverse these choices. In both cases, we obtain the decay factor $2^{-(33/16-\delta/2)m}$. Integrating against $|q_m(s)\widehat\psi_0(\rho)|$ and summing $2^{-l}$ over $l\geq l_0$, we bound the contribution by
	\begin{align*}
		&C\varepsilon_1 2^{(1+\delta)j+m-(33/16-\delta/2)m-(5/4+\delta)(\max(k_1,k_2))_-}
		\lesssim_{C_2}\varepsilon_1 2^{[-1/16+3\delta/2+(1+\delta)\delta^2]m} \lesssim\varepsilon_1 2^{-m/25}.
	\end{align*}
	In the first inequality, we used \eqref{eq:geometric-region} and $3(1+\delta)/2-(5/4+\delta)=1/4+\delta/2>0$. Exchanging the inputs proves the same estimate when $\partial_s$ falls on the second input. Since $\varepsilon_1\leq1$ and $2\gamma(m+j)\leq6\gamma m$ by \eqref{eq:pair-decay}, this completes the proof.
\end{proof}

\section{Small modulation and space--time resonance}
\label{sec:resonant-estimates}

We follow \cite[Section~8]{You2026a} to estimate the contribution of $l_1\leq l<l_0$ in Proposition~\ref{prop:reduced-slab}. We first consider $\max(j_1,j_2)>(1-3\delta^2)m$ for all choices of signs.

\subsection{Large spatial scales of the inputs}
\label{subsec:large-input-scales}

Fix $\mu,\nu=\pm$ and write $\Phi=\Phi_{\mu\nu}$. For $l_1\leq l<l_0$, we have $|\Phi|\leq2^{l+1}\leq2^{-C_2}\leq1/2$ on the support of the modulation cutoff by \eqref{eq:lowest-phase-index} and \eqref{eq:truncated-phase-cutoffs}. In particular, the $--$ contribution vanishes since $\Phi_{--}\geq3$.

Let $r_1\leq r_2\leq r_3$ be as in Lemma~\ref{lem:phase-gap}. On the support of the modulation cutoff, we have $r_1r_3\geq1/4$ by this lemma. Since $r_3\leq r_1+r_2\leq2r_2$, we get $r_1r_2\geq1/8$. Hence, for a nonzero contribution, the frequency indices must satisfy
\begin{equation}
	k_1+k_2\geq-C,\qquad k+\max(k_1,k_2)\geq-C,\qquad |k|\leq\delta^2m+C,
	\label{eq:small-modulation-indices}
\end{equation}
where the last inequality follows from \eqref{eq:dyadic-support-relations} and \eqref{eq:geometric-region}. We use \eqref{eq:small-modulation-indices} also after Fourier inversion of the modulation cutoff, since it only restricts the indices.

We will use the crude bound
\begin{equation}
	\begin{aligned}
		&\sum_{l=l_1}^{l_0-1}\sum_{j_1,j_2}2^{2k_+-(1/2-2\delta)k_-} \big\|Q_{jk}\mathcal T^{\mu\nu}_{m,l;k}[\ff_{1,j_1,k_1}^\mu,\ff_{2,j_2,k_2}^\nu]\big\|_{B_j}
		\lesssim (1+m)2^{m+(1+\delta)j}\lesssim 2^{3m}.
	\end{aligned}
	\label{eq:mixed-naive-normalization}
\end{equation}
Indeed, at fixed $s$, we apply \eqref{eq:fourier-volume} and sum in $j_1,j_2$ by \eqref{eq:summed-atom-bounds}. The frequency factors are bounded by \eqref{eq:frequency-factor}. Using \eqref{eq:strong-output-bound}, $\|q_m\|_{L^1}\lesssim2^m$, and $l_0-l_1\lesssim1+m$, we obtain \eqref{eq:mixed-naive-normalization}. The same estimate holds uniformly in $\rho$ if we replace the modulation cutoff by $e^{i2^{-l}\rho\Phi}$.

\begin{proposition}
	\label{prop:direct-low-modulation}
	For $\mu,\nu=\pm$, we have
	\begin{equation}
		\sum_{l=l_1}^{l_0-1}\sum_{\max(j_1,j_2)>(1-3\delta^2)m} 2^{2k_+-(1/2-2\delta)k_-} \big\|Q_{jk}\mathcal T^{\mu\nu}_{m,l;k}[\ff_{1,j_1,k_1}^\mu,\ff_{2,j_2,k_2}^\nu]\big\|_{B_j} \lesssim 2^{-\delta m/4}.
		\label{eq:direct-low-modulation-bound}
	\end{equation}
\end{proposition}

\begin{proof}
	In \eqref{eq:scalar-modulation-average-identity}, we take $\chi=\varphi$ for $l=l_1$ and $\chi=\varphi_0$ for $l>l_1$. As in Section~\ref{subsec:modulation-decomposition}, the shifted time $t'=s+2^{-l}\rho$ appears only in $e^{it'\Phi}$. Both input profiles are evaluated at $s$. Since $m+l\geq\delta m/8$, \eqref{eq:mixed-naive-normalization} and the rapid decay of $\widehat\chi$ bound the contribution of $|\rho|>2^{m+l-3}$ by $O_\delta(2^{-10m})$. For $|\rho|\leq2^{m+l-3}$, we have $t'\approx2^m$.
	
	Assume $j_1\geq j_2$. At fixed $s,t'$, we use \eqref{eq:large-J-strong-Lp} on the first input and \eqref{eq:large-J-summed-L24} on the second. By \eqref{eq:small-modulation-indices},
	\[
	2^{k_1/8-2(k_1)_+-3k_2/2}\lesssim 2^{13k_1/8-2(k_1)_+}\leq1.
	\]
	It follows that
	\begin{align*}
		&\sum_{j_1>(1-3\delta^2)m}\sum_{j_2\leq j_1} \|e^{-i\mu t'H}\ff_{1,j_1,k_1}^\mu(s)\|_{L^{24/11}} \|e^{-i\nu t'H}\ff_{2,j_2,k_2}^\nu(s)\|_{L^{24}}\\
		&\qquad\lesssim 2^{-(1+\delta/2)m} \sum_{j_1>(1-3\delta^2)m}2^{-(1+\delta)j_1} \lesssim 2^{-(1+\delta/2)m-(1+\delta)(1-3\delta^2)m}.
	\end{align*}
	For $j_2>j_1$, we interchange the inputs.
	
	The factor $2^{-2k_+}$ in \eqref{eq:output-multiplier-bound} cancels the high-frequency weight. We apply \eqref{eq:strong-output-bound} and \eqref{eq:bilinear-output-bernstein} with $p=24/11$, $q=24$, sum the norms as above, and integrate in $\rho$ and $s$. Since $\|q_m\|_{L^1}\lesssim 2^m$, the contribution for each $l$ is at most
	\begin{equation}
		\begin{aligned}
			&C2^{(1+\delta)[j-(1-3\delta^2)m]-(1/2-2\delta)k_--\delta m/2}+C2^{-10m}\\
			&\quad\lesssim_{C_2}2^{[-\delta/2+(9/2+2\delta)\delta^2]m}+2^{-10m} \lesssim_{C_2}2^{-\delta m/3}.
		\end{aligned}
		\label{eq:mixed-large-J-holder-budget}
	\end{equation}
	Here we used $j\leq(1+\delta^2)m+C_2$, $-k_-\leq\delta^2m+C$, and $\delta=10^{-2}$. Summing over the $O(1+m)$ values of $l$ proves \eqref{eq:direct-low-modulation-bound}.
\end{proof}

\subsection{Reduction to a neighborhood of the resonant set}
\label{subsec:retained-resonance}

It remains to consider the range
\begin{equation}
	l_1\leq l<l_0,\qquad \max(j_1,j_2)\leq(1-3\delta^2)m.
	\label{eq:resonant-region}
\end{equation}
For each pair $(j_1,j_2)$ in \eqref{eq:resonant-region}, we split the integral according to the size of $|\nabla_\eta\Phi|$. Set
\begin{equation}
	\kappa:=2^{\vartheta_0m}\big(2^{-m/2}+2^{\max(j_1,j_2)-m}\big) \lesssim2^{-2\delta^2m},
	\label{eq:NR-kappa}
\end{equation}
where $\vartheta_0=\delta^2$. Let $\widehat F$ and $\widehat G$ be supported in $\operatorname{supp}\varphi_{[k_1-2,k_1+2]}$ and $\operatorname{supp}\varphi_{[k_2-2,k_2+2]}$, respectively. In $\mathrm R_{m,l}$ and $\mathrm{NR}_{m,l}$, we suppress the signs, the frequency indices, and the dependence on $j_1,j_2$ through $\kappa$. We define
\begin{equation}
	\begin{aligned}
		\mathcal F\{\mathrm R_{m,l}[F,G]\}(\xi) &=\frac{\varphi_{[k-4,k+4]}(\xi)}{H(\xi)} \int_0^t q_m(s)\int_{\RR^3}e^{is\Phi} \varphi_l^{[l_1,\infty)}(\Phi) \varphi\!\left(\frac{|\nabla_\eta\Phi|}{\kappa}\right)
	\widehat F(s,\xi-\eta)\widehat G(s,\eta)\dd\eta\dd s.
	\end{aligned}
	\label{eq:R-atomic-definition}
\end{equation}
We define $\mathrm{NR}_{m,l}[F,G]$ by replacing $\varphi(|\nabla_\eta\Phi|/\kappa)$ with $1-\varphi(|\nabla_\eta\Phi|/\kappa)$ in \eqref{eq:R-atomic-definition}. Thus
\begin{equation}
	\mathcal T_{m,l;k}^{\mu\nu}[F,G]=\mathrm R_{m,l}[F,G]+\mathrm{NR}_{m,l}[F,G].
	\label{eq:R-NR-identity}
\end{equation}

\begin{proposition}
	\label{prop:gradient-remainder}
	For any $M\geq1$ and $\mu,\nu=\pm$, we have
	\begin{equation}
		\sum_{l=l_1}^{l_0-1}\sum_{\max(j_1,j_2)\leq(1-3\delta^2)m} 2^{2k_+-(1/2-2\delta)k_-} \big\|Q_{jk}\mathrm{NR}_{m,l}[\ff_{1,j_1,k_1}^\mu,\ff_{2,j_2,k_2}^\nu]\big\|_{B_j} \lesssim_M2^{-Mm}.
		\label{eq:NR-lower-closure}
	\end{equation}
\end{proposition}

\begin{proof}
	For $|\rho|\leq2^{m+l-3}$ in \eqref{eq:scalar-modulation-average-identity}, we have $t'=s+2^{-l}\rho\approx2^m$. Since $|\nabla_\eta\Phi|\geq\kappa$ on the support of the integrand, we apply Lemma~\ref{lem:scalar-nonstationary-phase} with
	\[
	\phi=2\Phi/\kappa,\qquad \Lambda=t'\kappa/2,\qquad \epsilon^{-1}=\max\{2^{j_1},2^{j_2},\kappa^{-1}\}.
	\]
	Then $|\nabla_\eta\phi|\geq1$ near the support, and for $|\alpha|\geq2$,
	\[
	|\partial_\eta^\alpha\phi| \lesssim\kappa^{-1}\|\partial^\alpha H\|_{L^\infty} \lesssim_\alpha\kappa^{-1} \leq\epsilon^{1-|\alpha|}.
	\]
	
	Each $\eta$-derivative falling on $1-\varphi(|\nabla_\eta\Phi|/\kappa)$ costs at most $C\kappa^{-1}$. By \eqref{eq:atom-moments}, each derivative falling on the $i$-th input costs at most $C2^{j_i}$. Thus, by \eqref{eq:NR-kappa}, each integration by parts gains a factor bounded by
	\[
	(\Lambda\epsilon)^{-1} \lesssim 2^{-m}\big(2^{\max(j_1,j_2)}\kappa^{-1}+\kappa^{-2}\big) \lesssim 2^{-\delta^2m}.
	\]
	We apply \eqref{eq:fourier-volume} after $M_\eta$ integrations by parts. For $|\rho|>2^{m+l-3}$, we apply \eqref{eq:fourier-volume} directly and use the rapid decay of $\widehat\varphi$ and $\widehat\varphi_0$. Thus, for integers $M_\eta,M_\rho\geq1$,
	\begin{equation}
		\begin{aligned}
			&\big\|Q_{jk}\mathrm{NR}_{m,l}[\ff_{1,j_1,k_1}^\mu,\ff_{2,j_2,k_2}^\nu]\big\|_{L^2}\\
			&\quad\lesssim_{M_\eta,M_\rho}2^{m-2k_++\frac32\min(k,k_1,k_2)} \big(2^{-M_\eta\delta^2m}+2^{-M_\rho(m+l)}\big) \prod_{i=1}^2 2^{-2(k_i)_++(1/2-2\delta)(k_i)_--(1-\delta)j_i}.
		\end{aligned}
		\label{eq:NR-atomic-bound}
	\end{equation}
	By \eqref{eq:strong-output-bound}, $j\leq(1+\delta^2)m+C_2$, and \eqref{eq:small-modulation-indices}, the sum on the left-hand side of \eqref{eq:NR-lower-closure} is bounded by
	\[
	C_{M_\eta,M_\rho}2^{3m}\big(2^{-M_\eta\delta^2m}+2^{-M_\rho\delta m/8}\big),
	\]
	where we used $m+l\geq\delta m/8$. Taking $\min\{M_\eta\delta^2,M_\rho\delta/8\}>M+3$ proves \eqref{eq:NR-lower-closure}.
\end{proof}

We now use both cutoffs in \eqref{eq:R-atomic-definition} before Fourier inversion.

\begin{lemma}
	\label{lem:small-J-localization}
	Assume \eqref{eq:geometric-region} and \eqref{eq:resonant-region}. If $\mu=-\nu$, then $\mathrm R_{m,l}$ vanishes. For $\mu=\nu=+$, the integrand in \eqref{eq:R-atomic-definition} is supported where
	\begin{equation}
		|\eta-\xi/2|\lesssim\kappa,\qquad \bigl||\xi|-\sqrt2\bigr|\lesssim 2^l+\kappa^2 .
		\label{eq:R-retained-support}
	\end{equation}
	In particular, both $\eta$ and $\xi-\eta$ lie near the input sphere $|\zeta|=2^{-1/2}$, away from $\operatorname{supp}A_{\geq1}$.
\end{lemma}

\begin{proof}
	By the oddness of $\nabla H$, we have
	\[
	\nabla_\eta\Phi =\nabla H\bigl(\mu(\xi-\eta)\bigr)-\nabla H(\nu\eta).
	\]
	On the support of the integrand in \eqref{eq:R-atomic-definition}, we have $|\Phi|\leq1/2$ and $|\nabla_\eta\Phi|\lesssim\kappa$. By~Lemma~\ref{lem:phase-gap}~and~\eqref{eq:velocity-hessian-sizes},
	\[
	\max\{|\nabla H(\xi-\eta)|,|\nabla H(\eta)|\}\gtrsim1.
	\]
	Since $\kappa\ll1$, it follows that
	\[
	|\nabla H(\nu\eta)+\theta\nabla_\eta\Phi|\gtrsim1,\qquad 0\leq\theta\leq1.
	\]
	Thus, by \eqref{eq:hessian-eigenvalues} and the mean value theorem applied to $(\nabla H)^{-1}$, we obtain
	\[
	|\mu(\xi-\eta)-\nu\eta|\lesssim|\nabla_\eta\Phi|\lesssim\kappa.
	\]
	For $\mu=-\nu$, the left-hand side equals $|\xi|$. By \eqref{eq:small-modulation-indices} and \eqref{eq:NR-kappa}, this would imply
	\[
	2^{-\delta^2m}\lesssim2^k\approx|\xi|\lesssim\kappa\lesssim2^{-2\delta^2m},
	\]
	which is impossible for $m>M_0$ if $M_0$ is sufficiently large.
	
	For $\mu=\nu=+$, we have $|\eta-\xi/2|\lesssim\kappa$. Since $\nabla_\eta\Phi_{++}(\xi,\xi/2)=0$ and $D^2H$ is bounded, Taylor's formula implies
	\[
	|p(\xi)|=|\Phi_{++}(\xi,\xi/2)|\lesssim|\Phi_{++}(\xi,\eta)|+|\eta-\xi/2|^2 \lesssim 2^l+\kappa^2{}\lesssim 2^{-C_2}+2^{-4\delta^2m}\ll1 .
	\]
	By \eqref{eq:hessian-eigenvalues}, $h'(r)-h'(r/2)>0$ for $r>0$. Thus $p(r\omega)$ is strictly increasing in $r$ and has a simple zero at $r=\sqrt2$ by Section~\ref{subsec:resonance-geometry}. This proves \eqref{eq:R-retained-support}. The localization of both inputs follows immediately from \eqref{eq:R-retained-support}.
\end{proof}

\subsection{The \texorpdfstring{$++$}{++} interaction near space--time resonance}

We now estimate the contribution of $\mathrm R_{m,l}$ for $\mu=\nu=+$. We write $\Phi=\Phi_{++}$ and omit the $+$ superscripts on the inputs. By Lemma~\ref{lem:small-J-localization} and \eqref{eq:geometric-region}, taking $C_2$ sufficiently large, we may assume
\begin{equation}
	|k|+|k_1|+|k_2|\leq C_2,\qquad j\leq m+2C_2.
	\label{eq:retained-bounded-frequencies}
\end{equation}

\begin{proposition}
	\label{prop:resonant-small-modulation}
	Assume \eqref{eq:retained-bounded-frequencies}. Then
	\begin{equation}
		\sum_{l=l_1}^{l_0-1} \sum_{\max(j_1,j_2)\leq(1-3\delta^2)m} 2^{2k_+-(1/2-2\delta)k_-}\bigl\|Q_{jk}\mathrm{R}_{m,l} [\ff_{1,j_1,k_1},\ff_{2,j_2,k_2}]\bigr\|_{B_j} \lesssim2^{-\delta m/10}.
		\label{eq:resonant-small-modulation}
	\end{equation}
\end{proposition}

\begin{proof}
	By symmetry, we may assume $j_1\geq j_2$. By Lemma~\ref{lem:small-J-localization}, we may choose a smooth cutoff $\chi_{\mathrm I}$ supported near $|\zeta|=2^{-1/2}$ such that $\chi_{\mathrm I}(\eta)=\chi_{\mathrm I}(\xi-\eta)=1$ on the support of the integrand in \eqref{eq:R-atomic-definition}. Set $g_i=\chi_{\mathrm I}(D)\ff_{i,j_i,k_i}$. By \eqref{eq:reprojected-atom-bounds}, \eqref{eq:localized-inputs}, and \eqref{eq:profile-derivative}, for $s\in I_m$ and $|\alpha|\leq3$,
	\begin{equation}
		\begin{aligned}
			\|\partial_\zeta^\alpha\widehat g_i(s)\|_{L^2} &\lesssim 2^{|\alpha|j_i-(1+\delta)j_i},\\
			\|\partial_\zeta^\alpha\widehat{\partial_s g_i}(s)\|_{L^2} &\lesssim 2^{|\alpha|j_i}\|P_{k_i}\partial_s\ff_i(s)\|_{L^2} \lesssim\varepsilon_1 2^{|\alpha|j_i-(9/8-\delta/2)m}.
		\end{aligned}
		\label{eq:resonant-input-moments}
	\end{equation}
	
	Write $\xi=r\omega$, $y=\eta-\xi/2$, and $t'=s+2^{-l}\rho$. As in the proof of Lemma~\ref{lem:small-J-localization}, the input cutoffs and $\varphi(|\nabla_\eta\Phi|/\kappa)$ imply
	\[
	2|y|\lesssim|\nabla_\eta\Phi|\lesssim\kappa,\qquad |r-\sqrt2|\leq2|y|+2\bigl||\eta|-2^{-1/2}\bigr|\ll1.
	\]
	
	Let $h_i=h_i(s)$, $i=1,2$, satisfy
	\[
	\operatorname{supp}\widehat h_i(s)\subseteq\operatorname{supp}\chi_{\mathrm I},\qquad \|\partial_\zeta^\alpha\widehat h_i(s)\|_{L^2}\lesssim_\alpha 2^{|\alpha|j_i}M_i,\qquad |\alpha|\leq3,
	\]
	for $s\in I_m$, with $M_i$ independent of $s$. Suppressing the dependence on $\rho$, we write
	\begin{align*}
		F(s,r,\omega) &=\frac{\varphi_{[k-4,k+4]}(\xi)}{H(\xi)} \int_{\RR^3}e^{it'[\Phi(\xi,\xi/2+y)-p(r)]} \varphi\!\left(\frac{|\nabla_\eta\Phi(\xi,\xi/2+y)|}{\kappa}\right)\\
		&\hspace{33mm}{}\times\widehat h_1(s,\xi/2-y)\widehat h_2(s,\xi/2+y)\dd y.
	\end{align*}
	For $h_i=g_i$, \eqref{eq:scalar-modulation-average-identity} gives
	\[
	\mathcal F\{\mathrm R_{m,l}[g_1,g_2]\}(\xi) =\int_{\RR}\widehat\chi(\rho)\int_0^t q_m(s)e^{it'p(r)} F(s,r,\omega)\dd s\dd\rho,
	\]
	where $\chi=\varphi$ for $l=l_1$ and $\chi=\varphi_0$ for $l>l_1$. We claim that, for $|\rho|\leq2^{m+l-3}$,
	\begin{equation}
		\|\partial_r^b F(s,r,\omega)\|_{L^2_\xi} \lesssim 2^{b(j_1+2\vartheta_0m)-3m/2+3j_2/2}M_1M_2, \qquad b=0,1.
		\label{eq:resonant-radial-amplitude}
	\end{equation}
	We differentiate in $r$ at fixed $s,\rho,\omega,y$ and set $y=\kappa v$, so that $|v|\lesssim1$. Since
	\[
	\Phi(\xi,\xi/2+\kappa v)-p(\xi) =2H(\xi/2)-H(\xi/2-\kappa v)-H(\xi/2+\kappa v),
	\]
	Taylor's formula implies, for $q\geq0$,
	\[
	\big|\nabla_{\xi,v}^q[\nabla_\eta\Phi(\xi,\xi/2+\kappa v)]\big|\lesssim_q\kappa,\qquad \big|\nabla_{\xi,v}^q\partial_r[\Phi(\xi,\xi/2+\kappa v)-p(\xi)]\big|\lesssim_q\kappa^2.
	\]
	By \eqref{eq:retained-bounded-frequencies} and the proof of Lemma~\ref{lem:small-J-localization}, the multiplier below is supported where $|\xi|\approx1$ and $|v|\lesssim1$. Thus, by the preceding estimates and rescaling,
	\[
	\left\|\partial_r^b\left[ \frac{\varphi_{[k-4,k+4]}(\xi)}{H(\xi)} \varphi\left(\frac{|\nabla_\eta\Phi(\xi,\xi/2+\kappa v)|}{\kappa}\right) \right]\right\|_{\mathcal S^\infty} \lesssim1,\qquad b=0,1.
	\]
	When $\partial_r$ falls on the exponential, the additional factor $it'\partial_r(\Phi-p)$ contributes at most $C2^m\kappa^2$ to the same bound.
	
	For the inputs, we use
	\[
	\partial_r\widehat h_i(\xi/2\pm y) =\frac{\omega}{2}\cdot(\nabla_\zeta\widehat h_i)(\xi/2\pm y).
	\]
	By Plancherel, \eqref{eq:dyadic-L1-Linfty}, and Cauchy--Schwarz, for $|\alpha|\leq1$,
	\[
	\begin{aligned}
		\|e^{-it'H}(x^\alpha h_1)\|_{L^2} &\lesssim 2^{|\alpha|j_1}M_1,\\
		\|e^{-it'H}(x^\alpha h_2)\|_{L^\infty} &\lesssim 2^{-3m/2}\|x^\alpha h_2\|_{L^1}\\
		&\lesssim 2^{-3m/2+3j_2/2}\|\langle 2^{-j_2}x\rangle^2x^\alpha h_2\|_{L^2} \lesssim 2^{-3m/2+(3/2+|\alpha|)j_2}M_2 .
	\end{aligned}
	\]
	Writing $e^{it'(\Phi-p)}=e^{it'(H(\xi)-p(\xi))}e^{-it'H(\xi-\eta)}e^{-it'H(\eta)}$ and applying \eqref{eq:bilinear-kernel-bound}, we obtain, for $b=0,1$,
	\[
	\begin{aligned}
		\|\partial_r^b F(s,r,\omega)\|_{L^2_\xi} &\lesssim (1+2^m\kappa^2+2^{j_1}+2^{j_2})^b\,2^{-3m/2+3j_2/2}M_1M_2\\
		&\lesssim 2^{b(j_1+2\vartheta_0m)}2^{-3m/2+3j_2/2}M_1M_2
	\end{aligned}
	\]
	by \eqref{eq:NR-kappa} and $j_2\leq j_1\leq m$. This proves \eqref{eq:resonant-radial-amplitude}.
	
	For $|\rho|>2^{m+l-3}$, we use \eqref{eq:fourier-volume} and the rapid decay of $\widehat\chi$ for $\chi=\varphi,\varphi_0,\psi_0$. Since $m+l\geq\delta m/4-1$,
	\[
	2^{m-l+(1+\delta)j}\int_{|\rho|>2^{m+l-3}}|\widehat\chi(\rho)|\dd\rho \lesssim_{\delta,C_2} 2^{-10m}.
	\]
	By \eqref{eq:R-retained-support}, $\mathcal F\{\mathrm R_{m,l}[g_1,g_2]\}$ is supported where $|r-\sqrt2|\lesssim2^l+\kappa^2$. For $h$ supported there, \eqref{eq:shell-output-L2} and \eqref{eq:retained-bounded-frequencies} imply
	\begin{equation}
		2^{2k_+-(1/2-2\delta)k_-}\|Q_{jk}\mathcal F^{-1}h\|_{B_j} \lesssim_{C_2}2^{(1+\delta)m}(2^l+\kappa^2+2^{-m})^{2\delta}\|h\|_{L^2_\xi}.
		\label{eq:resonant-radial-weight}
	\end{equation}
	Indeed, the weight in \eqref{eq:shell-output-L2} increases with $j\leq m+2C_2$. By \eqref{eq:NR-kappa} and \eqref{eq:lowest-phase-index},
	\[
	\kappa^2+2^{-m}\lesssim 2^{2\vartheta_0m}(2^{-m}+2^{2j_1-2m}) \lesssim 2^{j_1-(1-2\vartheta_0)m}\lesssim 2^{l_1+j_1}.
	\]
	Thus
	\[
	(2^l+\kappa^2+2^{-m})^{2\delta}\lesssim
	\begin{cases}
		2^{2\delta(l_1+j_1)},& l\leq l_1+j_1,\\
		2^{2\delta l},& l>l_1+j_1.
	\end{cases}
	\]
	
	We now prove an almost orthogonality estimate in time (for a related argument, see~\cite[Lemma~4.13]{IonescuPausader2014}). Fix $|\rho|\leq2^{m+l-3}$ and write $F(s)=F(s,r,\omega)$. On the support of $F$, we have $r\approx1$ and $p'(r)\gtrsim1$. Taking the Fourier transform in $s$ and changing variables from $r$ to $-p(r)$, we obtain
	\[
	\begin{aligned}
		\left\|\int_0^t q_m(s)e^{i(s+2^{-l}\rho)p(r)}F(s)\dd s\right\|_{L^2_\xi}^2 &=(2\pi)^2\left\|\mathcal F_s(q_m F)(-p(r),r,\omega)\right\|_{L^2_\xi}^2\\
		&\lesssim \|\mathcal F_s(q_m F)\|_{L^2(\RR\times S^2;L^\infty_r)}^2\\
		&\lesssim \|q_m F\|_{L^2_{s,\xi}} \|q_m\partial_r F\|_{L^2_{s,\xi}}.
	\end{aligned}
	\]
	In the last step, we used the Sobolev inequality in $r$ and Plancherel in $s$. By \eqref{eq:resonant-radial-amplitude} and $\|q_m\|_{L^2}^2\lesssim2^m$,
	\begin{equation}
		\left\|\int_0^t q_m(s)e^{i(s+2^{-l}\rho)p(r)}F(s)\dd s\right\|_{L^2_\xi} \lesssim 2^{(m+j_1)/2+\vartheta_0m-3m/2+3j_2/2}M_1M_2.
		\label{eq:resonant-time-orthogonality}
	\end{equation}
	
	Suppose first that $l\leq l_1+j_1$. We apply \eqref{eq:resonant-radial-weight} to $\mathcal F\{\mathrm R_{m,l}[g_1,g_2]\}$ and use \eqref{eq:resonant-time-orthogonality} with $h_i=g_i$ and $M_i=2^{-(1+\delta)j_i}$. Thus
	\begin{align*}
		&2^{2k_+-(1/2-2\delta)k_-}\|Q_{jk}\mathrm R_{m,l}[g_1,g_2]\|_{B_j}\\
		&\quad\lesssim 2^{(1+\delta)m+2\delta(l_1+j_1)} 2^{(m+j_1)/2+\vartheta_0m-3m/2+3j_2/2-(1+\delta)(j_1+j_2)}+2^{-10m}\\
		&\quad\lesssim 2^{(-\delta+3\delta^2/2)m-(1/2-\delta)(j_1-j_2)}+2^{-10m},
	\end{align*}
	where $l_1\leq-(1-\delta/4)m$ and $\vartheta_0=\delta^2$.
	
	Suppose now that $l>l_1+j_1$. On the support of $\varphi_l(\Phi)$, we have $|\Phi|\approx2^l$. Integrating by parts in $s$ and using $q_m(0)=0$, we obtain
	\[
	\begin{aligned}
		\int_0^t e^{is\Phi}q_m(s)\widehat g_1\widehat g_2\dd s &=\frac{e^{it\Phi}}{i\Phi}q_m(t)\widehat g_1(t)\widehat g_2(t) -\frac{1}{i\Phi}\int_0^t e^{is\Phi}q_m'(s)\widehat g_1\widehat g_2\dd s\\
		&\quad-\frac{1}{i\Phi}\int_0^t e^{is\Phi}q_m(s) \big(\partial_s\widehat g_1\,\widehat g_2+\widehat g_1\,\partial_s\widehat g_2\big)\dd s .
	\end{aligned}
	\]
	By \eqref{eq:R-retained-support}, $|r-\sqrt2|\lesssim 2^l+\kappa^2\lesssim2^l$. For the endpoint and the term with $q_m'$, we insert $\mathbf1_{\{|r-\sqrt2|\lesssim2^l\}}$ before expanding $\varphi_l(\Phi)/\Phi=2^{-l}\psi_0(2^{-l}\Phi)$ by Fourier inversion. With $h_i=g_i$ and $|\rho|\leq2^{m+l-3}$, the Sobolev inequality in $r$ and \eqref{eq:resonant-radial-amplitude} imply
	\[
	\|\mathbf1_{\{|r-\sqrt2|\lesssim2^l\}}F(s)\|_{L^2_\xi} \lesssim 2^{l/2}\|F(s)\|_{L^\infty_rL^2_\omega} \lesssim 2^{(l+j_1)/2+\vartheta_0m-3m/2+3j_2/2-(1+\delta)(j_1+j_2)} .
	\]
	For the last two terms, we apply \eqref{eq:resonant-time-orthogonality} with $(h_1,h_2)=(\partial_s g_1,g_2)$ or $(g_1,\partial_s g_2)$. By \eqref{eq:resonant-input-moments},
	\[
	M_1M_2\lesssim\varepsilon_1 2^{-(9/8-\delta/2)m-(1+\delta)j_2}.
	\]
	Thus, by \eqref{eq:resonant-radial-weight} and $|q_m(t)|+\|q_m'\|_{L^1}\lesssim1$,
	\begin{align*}
		&2^{2k_+-(1/2-2\delta)k_-}\|Q_{jk}\mathrm R_{m,l}[g_1,g_2]\|_{B_j}\\
		&\quad\lesssim 2^{(1+\delta)m+(2\delta-1)l+\vartheta_0m-3m/2+3j_2/2}\\
		&\qquad\quad{}\times\Big(2^{(l+j_1)/2-(1+\delta)(j_1+j_2)} +\varepsilon_1 2^{(m+j_1)/2-(9/8-\delta/2)m-(1+\delta)j_2}\Big)+2^{-10m}\\
		&\quad\lesssim 2^{(-\delta+\vartheta_0)m-j_1/2} +\varepsilon_1 2^{(-1/8-\delta/2+\vartheta_0)m+\delta j_1}+2^{-10m} \lesssim 2^{(-\delta+\vartheta_0)m},
	\end{align*}
	where we used $l>j_1-m$, $j_2\leq j_1\leq m$, and $\varepsilon_1\leq1$. Summing over $(l,j_1,j_2)$ in both ranges, we bound the left-hand side of \eqref{eq:resonant-small-modulation} by
	\[
	C_\delta(1+m)^3 2^{(-\delta+3\delta^2/2)m}\lesssim2^{-\delta m/10}.\qedhere
	\]
\end{proof}

\begin{proof}[Proof of Proposition~\ref{prop:reduced-slab}]
	By \eqref{eq:truncated-phase-cutoffs} and Propositions~\ref{prop:large-modulation} and~\ref{prop:direct-low-modulation}, it remains to consider \eqref{eq:resonant-region}. In \eqref{eq:R-NR-identity}, we estimate $\mathrm{NR}_{m,l}$ by Proposition~\ref{prop:gradient-remainder} with $M=1$. Since $\Phi_{--}\geq3$ and the $+-$ and $-+$ terms vanish by Lemma~\ref{lem:small-J-localization}, only the $++$ term remains in $\mathrm R_{m,l}$. In this case, \eqref{eq:retained-bounded-frequencies} holds. Applying Proposition~\ref{prop:resonant-small-modulation} and using \eqref{eq:pair-decay}, we obtain
	\[
	2^{2k_+-(1/2-2\delta)k_-}\big\|Q_{jk}\mathcal T_{m;k}^{\mu\nu}[\ff_{1,k_1}^\mu,\ff_{2,k_2}^\nu]\big\|_{B_j} \lesssim 2^{-2\gamma(m+j)}+2^{-\delta m/4}+2^{-m}+2^{-\delta m/10} \lesssim 2^{-2\gamma(m+j)}.
	\]
	This proves \eqref{eq:reduced-slab} and hence Proposition~\ref{prop:nonlinear-slab} by the reduction in Section~\ref{sec:common-estimates}.
\end{proof}

\section{Global existence and scattering}
\label{sec:closure}

\begin{proof}[Proof of Proposition~\ref{prop:bootstrap}]
	Assume \eqref{eq:initial-data}--\eqref{eq:bootstrap-assumption}. For $0\leq t_1\leq t_2\leq T$, choose the cutoffs $q_m$ for $[0,t_2]$. By Section~\ref{subsec:main-reduction}, we may use the same cutoffs with $t_1$ as the upper limit of integration. Since $\operatorname{supp}q_m\subset[0,2^{m+2}]$, the terms with $2^{m+2}<t_1$ cancel in $f(t_2)-f(t_1)$. By the Leibniz rule and Proposition~\ref{prop:nonlinear-profile}, we obtain
	\[
	\|f(t_2)-f(t_1)\|_Z \lesssim \varepsilon_1^2\sum_{\substack{m\geq0\\2^{m+2}\geq t_1}}2^{-\gamma m} \lesssim \varepsilon_1^2\langle t_1\rangle^{-\gamma}.
	\]
	Taking $t_1=0$ and using \eqref{eq:initial-data} and Proposition~\ref{prop:energy}, we obtain \eqref{eq:bootstrap-improvement}.
\end{proof}

\begin{proof}[Proof of Theorem~\ref{thm:main} and Remark~\ref{rem:Z-scattering}]
	By a standard contraction argument, \eqref{eq:main-cauchy-problem} has a unique solution $z\in C([0,T];H^{N_0})$, where $T>0$ depends only on $\|z_0\|_{H^{N_0}}$. For $T>0$ and $g\in H^2(\RR^3)$, we use the weighted estimate
	\begin{equation}
		\sup_{|t|\leq T}\|\langle x\rangle^{3/2-\delta}e^{itH}g\|_{L^2} \lesssim_T\|\langle x\rangle^{3/2-\delta}g\|_{L^2}+\|g\|_{H^2}.
		\label{eq:bounded-time-strong-weight}
	\end{equation}
	To prove \eqref{eq:bounded-time-strong-weight}, we may assume by density that $g\in\mathcal S(\RR^3)$. Since $H(\xi)-|\xi|^2=(H(\xi)+|\xi|^2)^{-1}\in W^{2,\infty}$, the argument in the proof of Corollary~\ref{cor:real-quadratic-beam} and the product rule imply
	\[
	\|[H,\langle x\rangle^{3/2-\delta}]g\|_{L^2} \lesssim \|\langle x\rangle^{3/2-\delta}g\|_{L^2} +\|\langle x\rangle^{1/2-\delta}\nabla g\|_{L^2}.
	\]
	Multiplying $2|\nabla g|^2=\Delta|g|^2-2\operatorname{Re}(\overline g\,\Delta g)$ by $\langle x\rangle^{1-2\delta}$ and integrating by parts, we obtain
	\[
	\begin{aligned}
		\|\langle x\rangle^{1/2-\delta}\nabla g\|_{L^2}^2 &=-\operatorname{Re}\int_{\RR^3}\langle x\rangle^{1-2\delta}\overline g\,\Delta g\dd x +\frac12\int_{\RR^3}(\Delta\langle x\rangle^{1-2\delta})|g|^2\dd x\\
		&\leq \|\langle x\rangle^{1-2\delta}g\|_{L^2}\|\Delta g\|_{L^2}+C\|g\|_{L^2}^2\\
		&\lesssim \|\langle x\rangle^{3/2-\delta}g\|_{L^2}\|g\|_{H^2}.
	\end{aligned}
	\]
	Here we used Cauchy--Schwarz and $|\Delta\langle x\rangle^{1-2\delta}|\lesssim\langle x\rangle^{-1-2\delta}\lesssim1$. We now apply these estimates to $e^{itH}g$ and conclude by unitarity on $H^2$ and Gronwall's inequality.
	
	Since spatial derivatives commute with $e^{itH}$, applying \eqref{eq:bounded-time-strong-weight} to $\partial^\alpha g$ for $|\alpha|\leq N_1+2$ and using the product rule, we obtain
	\[
	\sup_{|t|\leq T}\|\langle x\rangle^{3/2-\delta}e^{itH}g\|_{H^{N_1+2}} \lesssim_T \|\langle x\rangle^{3/2-\delta}g\|_{H^{N_1+2}}+\|g\|_{H^{N_1+4}}.
	\]
	Moreover, by the multiplier bound in the proof of Corollary~\ref{cor:real-quadratic-beam} and the product rule,
	\[
	\|\langle x\rangle^{3/2-\delta}H^{-1}(z^\mu z^\nu)\|_{H^{N_1+2}} \lesssim\|\langle x\rangle^{3/2-\delta}z\|_{H^{N_1+2}}\|z\|_{H^{N_0}}.
	\]
	Since $N_1+4\leq N_0$, the contraction argument also applies in the weighted space. By Duhamel's formula and Gronwall's inequality, we have
	\[
	\sup_{0\leq t\leq T}\|\langle x\rangle^{3/2-\delta}z(t)\|_{H^{N_1+2}}<\infty
	\]
	whenever $\sup_{0\leq t\leq T}\|z(t)\|_{H^{N_0}}<\infty$. By density, \eqref{eq:bounded-time-strong-weight} and \eqref{eq:weighted-profile-norms} then imply $f\in C([0,T];Z)$.
	
	By \eqref{eq:weighted-profile-norms}, we have
	\[
	\|z_0\|_{H^{N_0}}+\|z_0\|_Z\lesssim\varepsilon_0.
	\]
	For smooth data, we close the bootstrap by \eqref{eq:bootstrap-improvement}, taking $\varepsilon_1=C\varepsilon_0$, with $C$ sufficiently large and $\varepsilon_*$ sufficiently small. Global existence follows by continuation.
	
	Approximating $z_0$ by smooth data in the norm of Theorem~\ref{thm:main}, we obtain convergence of the solutions in $C([0,T];H^{N_0})$ and of the profiles in $C([0,T];Z)$ for every $T>0$.
	Thus, by the estimate in the proof of Proposition~\ref{prop:bootstrap}, we have
	\[
	\|f(t_2)-f(t_1)\|_Z\lesssim\varepsilon_0^2\langle t_1\rangle^{-\gamma}, \qquad 0\leq t_1\leq t_2.
	\]
	By completeness of $Z$, there exists $f_\infty\in Z$ such that $$\|f(t)-f_\infty\|_Z\lesssim\varepsilon_0^2\langle t\rangle^{-\gamma}$$ for all $t\geq0$.
	
	Applying \eqref{eq:sector-decay-Linfty} to $\partial^\alpha f(t)$ and $\partial^\alpha(f(t)-f_\infty)$ for $|\alpha|\leq N_1$, we obtain the $W^{N_1,\infty}$ bounds for $z(t)$ and $z(t)-e^{-itH(D)}f_\infty$, respectively.
	
	To prove scattering in $H^{N_0}$, let $w$ be as in the proof of Proposition~\ref{prop:energy}. By \eqref{eq:energy-correction-bound}, we have $e^{itH}w(t)\to f_{\infty}$ in $L^2$. By Duhamel's formula for $w$ and \eqref{eq:quadratic-energy}--\eqref{eq:cubic-energy}, we obtain $f_{\infty}\in H^{N_0}$ and, for every $t\geq0$,
	\[
	\begin{aligned}
		\|f(t)-f_{\infty}\|_{H^{N_0}} &\leq\|w(t)-z(t)\|_{H^{N_0}} +\int_t^\infty\|(i\partial_s-H)w(s)\|_{H^{N_0}}\dd s\\
		&\lesssim\varepsilon_0^2\langle t\rangle^{-3/4+\delta/4} +\varepsilon_0^2\langle t\rangle^{-\delta} +\varepsilon_0^3\langle t\rangle^{-1/2+\delta/2}\\
		&\lesssim\varepsilon_0^2\langle t\rangle^{-\delta}.
	\end{aligned}
	\]
	Applying $e^{-itH(D)}$ proves the scattering estimate for $z$.
	
	Finally, let $1\leq|\beta|\leq N_1+1$. For the sum over $k\leq0$, we apply Bernstein's inequality and Proposition~\ref{prop:linear-decay}\textup{(iii)}, using $2^{|\beta|k}\leq2^{2k}$ when $|\beta|\geq2$. For $k>0$ and $t\geq1$, we write $\partial^\beta=\partial_i\partial^\alpha$ with $|\alpha|\leq N_1$. By Bernstein's inequality and \eqref{eq:dyadic-Linfty},
	\[
	\sum_{k>0}\|P_k\partial^\beta z(t)\|_{L^\infty} \lesssim \sum_{k>0}2^k\|P_k\partial^\alpha z(t)\|_{L^\infty} \lesssim \|f(t)\|_Z t^{-1-\delta}\sum_{k>0}2^{-(1/2+\delta)k}.
	\]
	For $0\leq t\leq1$, the spatial derivative estimates in Remark~\ref{rem:Z-scattering}\textup{(2)} follow from the uniform $H^{N_0}$ bound and the Sobolev embedding $H^{N_0}\hookrightarrow W^{N_1+1,\infty}$. This completes the proof of Theorem~\ref{thm:main} and Remark~\ref{rem:Z-scattering}.
\end{proof}

\subsection*{Acknowledgment}
The author would like to thank Wilhelm Schlag for many helpful discussions.
The author would also like to thank the Department of Mathematics at Yale University for its support in 2026.
The author was supported by the NSF under grant DMS-2350356.

\subsection*{AI disclosure}
The author used GPT-6.2, 6.3 Astra and GPT-6.1 Sol to assist with searching for relevant literature, reviewing calculations in the proof, proofreading and language editing. The author reviewed all revisions and takes full responsibility for the mathematical content of the manuscript.

\end{document}